\documentclass[reqno,11pt]{amsart}

\usepackage[a4paper,left=23mm,right=23mm,top=30mm,bottom=30mm,marginpar=25mm]{geometry}

\usepackage{amssymb}

\usepackage{xcolor}
\usepackage[final]{graphicx}
\usepackage{tikz}
\usetikzlibrary{arrows.meta,calc}

\usepackage{comment}

\usepackage{hyperref}

\numberwithin{equation}{section}

\newtheoremstyle{thmlemcorr}{10pt}{10pt}{\itshape}{}{\bfseries}{.}{10pt}{{\thmname{#1}\thmnumber{ #2}\thmnote{ (#3)}}}
\newtheoremstyle{defi}{10pt}{10pt}{\itshape}{}{\bfseries}{.}{10pt}{{\thmname{#1}\thmnumber{ #2}\thmnote{ (#3)}}}
\newtheoremstyle{remexample}{10pt}{10pt}{}{}{\bfseries}{.}{10pt}{{\thmname{#1}\thmnumber{ #2}\thmnote{ (#3)}}}

\theoremstyle{thmlemcorr}
\newtheorem{theorem}{Theorem}
\numberwithin{theorem}{section}
\newtheorem{lemma}[theorem]{Lemma}
\newtheorem{corollary}[theorem]{Corollary}
\newtheorem{proposition}[theorem]{Proposition}

\theoremstyle{defi}
\newtheorem{definition}[theorem]{Definition}

\theoremstyle{remexample}
\newtheorem{remarkx}[theorem]{Remark}
\newenvironment{remark}
  {\pushQED{\qed}\remarkx}
  {\popQED\endremarkx}

\renewcommand{\epsilon}{\varepsilon}
\newcommand{\eps}{\epsilon}
\newcommand{\N}{\mathbb{N}}
\newcommand{\R}{\mathbb{R}}
\newcommand{\Ibb}{\mathbb{I}}
\newcommand{\Acal}{\mathcal{A}}
\newcommand{\Mcal}{\mathcal{M}}

\newcommand{\Scald}{\R^{d\times d}_{\text{\rm sym}}}
\newcommand{\Scaltwo}{\R^{2\times 2}_{\text{\rm sym}}}
\newcommand{\Scalthree}{\R^{3\times 3}_{\text{\rm sym}}}
\newcommand{\Scalmd}{\R^{m(d)\times m(d)}_{\text{\rm sym}}}

\newcommand{\Rskew}{\R_{\text{skew}}}

\DeclareMathOperator{\curl}{curl}
\DeclareMathOperator{\rank}{rank}
\newcommand{\cof}{{\rm cof\,}}

\newcommand{\Kspc}{K^{\rm spc}}

\newcommand{\ase}{\color{black}}

\title[Carath\'eodory formulas for symmetric polyconvexity]{Carath\'eodory formulas for \\ symmetric polyconvex hulls and envelopes}

\dedicatory{Dedicated to the memory of Robert V.~Kohn (1953--2026)}

\author{Omar Boussaid}
 \address{Laboratory of Innovation in Mathematics and Applied Sciences (LIMAS) \\ National Higher School of Mathematics, 
 P.O.Box 75, Mahelma 16093, Sidi Abdellah (Algiers), Algeria}
  \email{omar.boussaid@nhsm.edu.dz}
\author{Carolin Kreisbeck}
\address{Mathematisch-Geographische Fakult\"at, Katholische Universit\"at Eichst\"att-Ingolstadt, Osten\-stra{\ss}e 28, 85072 Eichst\"att, Germany}
\email{carolin.kreisbeck@ku.de}
\author{Anja Schl\"omerkemper}
 \address{Institute of Mathematics, University of W\"urzburg, Emil-Fischer-Str. 40, 97074 W\"urzburg, Germany; corresponding author}
 \email{anja.schloemerkemper@uni-wuerzburg.de}

\begin{document}


%
\begin{abstract}

Symmetric polyconvexity is a sufficient condition for symmetric
quasiconvexity, a central notion in the variational analysis of geometrically linear elasticity. We establish Carath\'eodory-type formulas for symmetric polyconvex envelopes
of functions and for symmetric polyconvex hulls of compact sets in dimensions two and three.
These formulas build on a
Jensen-type characterization of symmetric polyconvex functions and involve an inequality constraint on the second-order minors of the matrices entering the convex combinations.
On this basis, we reconsider  known results on compact sets with few
symmetrized rank-one connections, 
including the sets  arising in the two- and
three-well problems, which yields simple proofs. Our main application is
the computation of the symmetric polyconvex hull of $T_3$-structures, which
provides an explicit outer bound on their symmetric quasiconvex hull in terms
of simple algebraic inequalities.
\vspace{8pt}

\vspace{8pt}

\vspace{8pt}

\noindent\textsc{Date:} \today.
\end{abstract}
 
 \maketitle


\section{Introduction} 

The study of microstructure in solid mechanics, for instance in
solid--solid phase transitions of shape memory alloys, naturally leads to variational problems
without solutions. In the direct method of the calculus of variations, the existence of minimizers of integral functionals depending on the deformation gradient hinges on weak lower semicontinuity, which relies on suitable convexity properties of the energy density.
If these fail, as is typical for materials with multiple energy wells, the infimum need not be attained, and minimizing sequences develop increasingly fine oscillations, the signature of microstructure~\cite{BaJ87}.
This motivates relaxation theory, which is concerned with finding closely
related well-posed problems that capture the effective material response via suitable convexification.
In nonlinear elasticity, the natural notion is quasiconvexity, a generalized
convexity condition going back to Morrey~\cite{Mor52}. 
Relaxation then amounts to quasiconvexification~\cite{AcerbiFusco, Dac08}. More
precisely, the effective energy density is the quasiconvex envelope of the
original one, and the macroscopic stress-free states are described via the
quasiconvex hull of its zero set, namely as solutions of the relaxed
differential inclusion in which the deformation gradient takes values in this hull~\cite{BaJ87, Mulllerlecturenotes}. 

Since quasiconvexity is notoriously difficult to verify, one typically
resorts to more tractable conditions, namely the necessary condition of
rank-one convexity and  the sufficient condition of polyconvexity,
introduced by Ball~\cite{Bal77}, where a function defined on the set of matrices is polyconvex if it can be written as a convex function of all minors of its argument; for more background on these notions of generalized convexity and their
relations, see e.g.~\cite{Dac08}. 
For small strains, one commonly works in the geometrically linear
setting, where the energy depends only on the symmetrized 
deformation gradient or, equivalently, on the linear strain. 
Analogously to the nonlinear setting, a hierarchy of convexity notions
is built on the symmetrized gradient, namely symmetric quasiconvexity,
which is implied by symmetric polyconvexity and implies symmetric
rank-one convexity, see e.g.~\cite{Zha02, BKS19} and the references therein.

Our main goal in this work is to derive computable and conceptually simple
outer bounds on symmetric quasiconvex hulls of compact sets via symmetric
polyconvexification. Since symmetric polyconvexity implies symmetric
quasiconvexity, the symmetric polyconvex hull always contains the symmetric
quasiconvex hull and thus yields such a bound, provided that it can be
determined explicitly. Likewise, on the level of functions, symmetric
polyconvex envelopes provide lower bounds on symmetric quasiconvex
envelopes. Other approaches to bounds of this kind include the translation
method, which relies on specific quasiconvex
functions~\cite{Fir91, Milton, Che12}, and lower bounds on the
quasiconvex envelope of the distance function near exposed edges of the
convex hull without compatible connections~\cite{Tang:2008aa}, whose
constants, however, are hard to make explicit.

We now look more closely into symmetric polyconvexity. Following~\cite[Definition~2.1]{BKS19}, a real-valued function $f$ on the
space $\Scald$ of symmetric $(d\times d)$-matrices is called symmetric
polyconvex if its extension to $\R^{d\times d}$, given by evaluating $f$ in the symmetric part of a matrix, is polyconvex in the classical sense. 
In our earlier work~\cite{BKS19}, we showed for $d\in \{2,3\}$ that symmetric polyconvex functions
can be represented as convex functions of the matrix and its second-order
minors, namely its determinant in two and its cofactor matrix in three
dimensions, subject to a monotonicity condition with respect to the minors.
Precisely, by~\cite[Theorems~4.1 and~5.1]{BKS19},
a function $f:\Scald\to\R$ is symmetric polyconvex if and only if there exists
a convex function $g$ such that
\begin{align}\label{representation_old}
f(\varepsilon)=
\begin{cases}
g(\varepsilon,\det\varepsilon) & \text{if } d=2,\\[2pt]
g(\varepsilon,\cof\varepsilon) & \text{if } d=3,
\end{cases} \qquad  \text{for all $\varepsilon\in\Scald$,}
\end{align}
where $g$ is nonincreasing in its second variable if $d=2$, and the
subdifferential of $g$ with respect to its second variable consists of
negative semidefinite matrices if $d=3$.
This characterization was recently extended to arbitrary dimensions in~\cite{MerabetBoussaid2025}, where the representation still involves only second-order minors.

 Let us briefly place this definition of symmetric polyconvexity in the
context of more abstract notions of polyconvexity. In the general
framework of problems with linear PDE constraints given by constant-rank
operators~$\Acal$~\cite{FoM99}, which covers both nonlinear and
linearized elasticity, Guerra and Rai\c{t}\u{a}~\cite{GuR22}
distinguish
between $\Acal$-polyconvexity, defined via suprema of
$\Acal$-quasiaffine functions, and the weaker notion of extrinsic
$\Acal$-polyconvexity, which requires classical polyconvexity after
composition with a suitable linear map. For $\Acal=\curl\curl$,
symmetric polyconvexity as introduced above is the extrinsic notion, whereas
$\Acal$-polyconvexity reduces to convexity, since there are no non-affine null Lagrangians for $d=2,3$~\cite{BKS19}. 
Further
related concepts include $\Acal$-polyconvexity in the sense of~\cite{BaP23},  exterior and interior convexity notions for
functions of differential forms~\cite{BDS15, BaS16,
BaS16Advances, Sil18}, as well as $s$-polyconvexity, where the
dependence is only on minors up to order~$s$~\cite{BCO81, Sil07}.

We define symmetric polyconvex envelopes and hulls in
analogy with the classical setting, meaning that the symmetric polyconvex envelope
$f^{\rm spc}$ of a function $f:\Scald\to \R$ is the supremum of all symmetric polyconvex
functions below $f$, and the symmetric polyconvex hull $E^{\rm spc}$ of a compact set
$E\subset \Scald$ consists of all matrices that cannot be separated from $E$ by symmetric
polyconvex functions; see Section~\ref{sec:definitions_gsc} for details and more on
generalized notions of convexity.\smallskip

In classical convex analysis, Carath\'eodory's theorem (\cite{Caratheodory1907}, see also e.g.~\cite[Theorem~2.13]{Dac08}) is a fundamental result  stating that every
point of the convex hull of a set $E\subset \mathbb{R}^n$ with $n\in \N$ is a convex combination
of at most $n+1$ of its points. Moreover, the value of the convex envelope of a function $f:\R^n\to\R$ at a point $x\in \R^n$ is obtained by taking the
infimum of all convex combinations of values of $f$ at $n+1$ points whose corresponding convex combination equals $x$. The bounds on the number of required points make the computation of convex hulls and envelopes considerably more tractable, since they reduce it to finite-dimensional problems of fixed size.

For polyconvexity, analogous formulas based on convex combinations in the space
of minors have long been known in arbitrary dimensions. Specifically, for $d\in\{2,3\}$ and $f:\R^{d\times d}\to\R$ bounded
from below, the polyconvex envelope of $f$ is given by
\begin{align}\label{fpc_classical} 
f^{\rm pc}(F)=\inf\Big\{\sum_{i=1}^{\tau(d)+1}\lambda_i f(F_i):\ \lambda_i\in [0,1],\ F_i\in \R^{d\times d}, \sum_{i=1}^{\tau(d)+1}\lambda_i=1,\ \sum_{i=1}^{\tau(d)+1}\lambda_i T(F_i)=T(F)\Big\} 
\end{align}
for $F\in\R^{d\times d}$, and the polyconvex hull of a compact set
$K\subset\R^{d\times d}$ is
\begin{align} \label{Kpc_classical}
K^{\rm pc}=\Big\{F\in \R^{d\times d}:\ \exists\, \lambda_i\in [0,1],\ F_i\in K, \sum_{i=1}^{\tau(d)+1}\lambda_i=1,\ \sum_{i=1}^{\tau(d)+1}\lambda_i T(F_i)=T(F)\Big\},
\end{align}
see~\cite[Theorems~6.8 and~7.14]{Dac08}. Here, $T(F)$ denotes the vector of
minors of $F\in\R^{d\times d}$, that is, $T(F)=(F,\det F)\in\R^{\tau(2)}$ if
$d=2$ and $T(F)=(F,\cof F,\det F)\in\R^{\tau(3)}$ if $d=3$ with $\tau(2)=5$ and $\tau(3)=19$.

In the present paper, we deduce Carath\'eodory-type representations in the
same spirit for symmetric polyconvex hulls and envelopes. As we will see, the
invariance under the addition of skew-symmetric matrices leads to two
substantial differences from the well-known formulas for polyconvexity.
To describe our results, let $d\in\{2,3\}$ and denote by $M(\eps)$ the
second-order minors of $\eps\in\Scald$, that is, $M(\eps)=\det\eps$ if
$d=2$ and $M(\eps)=\cof\eps$ if $d=3$. With $m(d)=\frac{d(d-1)}{2}$, let
\[
\rho(d)=\frac{d(d+1)}{2}+\frac{m(d)(m(d)+1)}{2}
\]
be the dimension of the linear space containing the first- and second-order
minors $(\eps,M(\eps))$ for all $\eps\in\Scald$. 
As a first result, which is of independent interest and forms the basis
for the rest of the paper, we prove an alternative characterization of
symmetric polyconvex functions.  Unlike the representation
in~\eqref{representation_old},  the new characterization  does not rely on the somewhat implicit
existence of a convex function, and is therefore more direct. 
Specifically, Theorem~\ref{theo:charfunctions23}, which can be viewed as a Jensen-type inequality, states that
$f:\Scald\to\mathbb{R}$ is symmetric polyconvex if and only if it has a
symmetric polyconvex lower bound and, for all $\eps_i\in\Scald$ and
$\lambda_i\in[0,1]$ with $\sum_{i=1}^{\rho(d)+1}\lambda_i=1$,
\[
f\Bigl(\sum_{i=1}^{\rho(d)+1}\lambda_i\eps_i\Bigr)
\leq \sum_{i=1}^{\rho(d)+1}\lambda_i f(\eps_i)
\quad\text{whenever}\quad
M\Bigl(\sum_{i=1}^{\rho(d)+1}\lambda_i\eps_i\Bigr)
\geq \sum_{i=1}^{\rho(d)+1}\lambda_i M(\eps_i),
\]
noting that, here and throughout, for $d=3$, inequalities between cofactor
matrices are understood in the sense of the Loewner order, that is, their difference is positive semidefinite.
Our proof strategy combines ideas from the analogous characterization
of classical polyconvexity in the non-symmetric setting,
cf.~\cite[Theorem~5.6]{Dac08}, with the earlier
characterization~\eqref{representation_old} from~\cite{BKS19} and with
elementary algebraic properties of second-order minors.

As a consequence of the above Jensen-type characterization of symmetric polyconvex functions, we obtain in Corollary~\ref{cor:fspc} the following
formula for the symmetric polyconvex envelope of a function $f:\Scald\to \R$, namely, for $\eps\in \Scald$,
\begin{equation*}\label{fspc_intro}
\begin{split}
f^{\rm spc}(\eps)=\inf\Bigl\{\sum_{i=1}^{\rho(d)+1}\lambda_i f(\eps_i):\
&\lambda_i\in[0,1],\ \eps_i\in\Scald,\ \sum_{i=1}^{\rho(d)+1}\lambda_i=1,\
\eps=\sum_{i=1}^{\rho(d)+1}\lambda_i\eps_i,\\
&M(\eps)\ge\sum_{i=1}^{\rho(d)+1}\lambda_i M(\eps_i)\Bigr\};
\end{split}
\end{equation*}
for a related result, see also the paper in preparation~\cite{GK26}.

 Regarding symmetric polyconvex hulls, we show as  one of our main results in Theorem~\ref{carasympol3d} that for compact
$K\subset\Scald$, 
\begin{align}\label{Kspc_intro}
K^{\rm spc}=\Bigl\{\eps \in \Scald: \exists\, \lambda_i\in [0,1],\ \eps_i\in K, \sum_{i=1}^{\rho(d)+1}\lambda_i=1,\ \eps =\sum_{i=1}^{\rho(d)+1}\lambda_i\eps_i, \
M(\eps)\ge \sum_{i=1}^{\rho(d)+1}\lambda_i M(\eps_i)\Bigr\},
\end{align}
where the main
ingredients in the proof are the separation theorem for convex sets and standard subdifferential calculus for convex functions.

A few remarks on these results are in order. 
We first observe that the new representations~\eqref{fspc_intro}
and~\eqref{Kspc_intro} are intrinsic to~$\Scald$, in the sense that
they involve symmetric matrices only. A direct application of the
classical characterizations~\eqref{fpc_classical}
and~\eqref{Kpc_classical} would also involve skew-symmetric
matrices and thus leave $\Scald$, see also Remark~\ref{rem:fspc}. 
Second, in contrast with the non-symmetric case, only second-order
minors appear, and the equality constraints of classical polyconvexity
are replaced by inequalities (in the Loewner sense for $d=3$). 
Finally, it remains open whether the number $\rho(d)+1$ of points in
the convex combinations is indeed optimal; this question is currently
being investigated, under slightly stronger assumptions, in the ongoing
work~\cite{GK26}.

\smallskip

Beyond its theoretical interest, the representation formula~\eqref{Kspc_intro}
provides a practical tool for computing symmetric polyconvex hulls explicitly,
and hence outer bounds on symmetric quasiconvex hulls. 
 To illustrate this, we focus primarily on compact sets
$K\subset\Scald$ of stress-free strains arising in geometrically linear two- and
three-well problems in dimensions $d=2,3$. In this context, the
symmetric quasiconvex hull $K^{\rm sqc}$ corresponds to the macroscopic
linear strains
attainable by stress-free microstructures, that is, to the weak limits of sequences of symmetrized gradients approaching $K$. The flexibility of such approximate solutions, in the sense that
$K^{\rm sqc}$ is strictly larger than $K$, depends crucially on the
compatibility of the elements of $K$, that is, on whether two strains are compatible, that is, symmetrized rank-one connected, and can thus be joined by a laminate, see~\eqref{compat} for the precise definition.

The analysis of geometrically linear multi-well problems owes a lot to
Robert V. Kohn.  In his
seminal work~\cite{Koh91}  on the double-well problem, he determined the relaxation of the energy
for equal elastic moduli, where simple laminates are optimal (see
also~\cite{AllaireKohn1994}). The relation between linear and nonlinear
models was addressed  by him in~\cite{Koh90}. Bhattacharya, Firoozye, James and Kohn \cite{BFJK94} studied gradient Young measures for imcompatible elastic wells and, in particular, $T_3$-structures of incompatible strains, which we further discuss  below.  First, we mention some other literature based on  these   achievements.

 For relaxing two-well energies  with unequal elastic moduli\color{black}, second-order laminates may be required~\cite{ChB08}. 
In the case of three wells, explicit results are available for particular choices of
the three stress-free strains~\cite{SW-threewell}, and with similar
techniques the quasiconvex hulls of three divergence-free wells have been
fully characterized~\cite{PS09}. 
 
Regarding the discussion of effective stress-free states in linear three-well problems, however,
explicit hulls are still known only in a few cases. In two dimensions, Capella and Morales~\cite{CaM22_CalcVar} derived bounds for the hulls of three-well sets in the setting
closest to ours, and studied the hulls of coplanar $n$-well
problems~\cite{CaM22_JoE}. In three dimensions, the symmetric lamination convex hull of three-well sets with exactly two compatible pairs was characterized in terms of two scalar compatibility indices~\cite{YEB26}, and it was shown that the symmetric lamination, quasiconvex and polyconvex hulls coincide whenever the set contains a rank-one compatible pair.   
Concrete $n$-well sets arise from martensitic phase transformations, where the wells are the stress-free strains of the martensite variants. Rigidity and flexibility properties of the associated problems have been studied, for instance, for the cubic-to-orthorhombic~\cite{Ruland16},
cubic-to-trigonal~\cite{RuelandSimon23} and hexagonal-to-rhombic~\cite{RZZ20} transformations, and for cubic-to-monoclinic transformations, non-laminate microstructures were constructed via $T_3$-structures~\cite{ChS13}, which we discuss in more detail below.

As a first proof of concept, we revisit two-well sets
$K=\{\xi_1,\xi_2\}\subset\Scald$ with $d=2,3$. Our approach immediately
recovers the classical result that the symmetric quasiconvex hull of $K$
coincides with the segment $[\xi_1,\xi_2]$ if $\xi_1$ and $\xi_2$ are
compatible,  and with $K$ itself otherwise~\cite{Koh91, Bha93, BFJK94}, and shows that the same holds for the symmetric polyconvex hull. 
Next, let us turn to the two-dimensional setting, where we recover and
sharpen results of~\cite{CaM22_CalcVar} for three-well sets $K=\{\xi_1,\xi_2,\xi_3\}$ spanning a two-dimensional affine subspace. If $K$ contains one or two compatible pairs, none of which is rank-one compatible, the symmetric polyconvex hull $K^{\rm spc}$ computed in Proposition~\ref{prop:comparison} coincides with the outer bound on the symmetric quasiconvex hull in~\cite[Theorem~2]{CaM22_CalcVar}.  
If $K$ contains a rank-one compatible pair, formula~\eqref{Kspc_intro} helps to show (see Proposition~\ref{prop:rank-compatible}) that the symmetric polyconvex hull coincides with the symmetric lamination convex hull, so that all symmetric generalized convex hulls agree and are generated by successive laminations. In particular, the identity between the symmetric quasiconvex and symmetric lamination convex hulls shown in~\cite{CaM22_CalcVar} carries over to the symmetric polyconvex hull.
Finally, Proposition~\ref{KAB2} treats sets $K$ with at most one
compatible pair. For pairwise incompatible $K$ and $d=2$, all symmetric
generalized convex hulls coincide with~$K$,
recovering~\cite[Theorem~2.3]{BFJK94}; for $d=3$, however, pairwise incompatible sets need not be symmetric polyconvex. If $K$
contains exactly one compatible pair, the symmetric lamination and
polyconvex hulls coincide in two dimensions when the difference of this pair has rank one, but may differ if it has rank two or in three dimensions.

Our main application of the Carath\'eodory-type
characterization~\eqref{Kspc_intro} is the explicit computation of the
symmetric polyconvex hull of the $T_3$-structure introduced in~\cite{BFJK94}. It
consists of a set $K_3\subset\mathbb{R}^{3\times 3}_{\mathrm{sym}}$ of three
pairwise incompatible strains whose symmetric rank-one convex hull
$K_3^{\rm src}$ is nevertheless nontrivial, which makes it a key example of
flexibility despite pairwise incompatibility. More precisely, the strains lie
cyclically on the extensions of the edges of an inner triangle with
compatible edges, and $K_3^{\rm src}$ contains this triangle together with three attached arms, see~\cite[Section~3]{BFJK94} and also~\cite[Proposition~4.9]{ChS13}, as well as Figure~\ref{fig:T3}.
 Consequently, the associated differential inclusion is not rigid on the level
of approximate solutions. In a recent paper~\cite{IKRTZ2026}, the authors 
show that, in contrast, exact solutions are rigid. They also derive a
quantitative rigidity estimate and a scaling law for a singularly perturbed
version of the problem, complemented by numerical simulations of the
resulting microstructures. This establishes the $T_3$-structure as the
symmetrized-gradient analogue of the Tartar square for the
gradient~\cite{Tartar1993, Sverak1993, FarSze2008}.

In Proposition~\ref{lem:T3spc}, we evaluate the representation~\eqref{Kspc_intro} for $K_3$ to compute $K_3^{\rm spc}$. This  yields an outer bound on the symmetric quasiconvex hull $K_3$, which complements the inner bound $K_3^{\rm src}$ discussed above, but is strictly
larger than it. Besides the general approaches mentioned above~\cite{Tang:2008aa, Milton, Fir91, Dac08},
which in particular apply to $K_3$, numerical bounds for related sets were obtained in the context of cubic-to-monoclinic phase
transformations~\cite{SCFW15, FHS16}. 
The advantage of our bound is that it is elementary, fully
explicit and conceptually easy to grasp. To the best of
our knowledge, a precise characterization of the symmetric quasiconvex hull
of $K_3$ is currently not available, cf.~\cite[Section~8]{PS09}.\smallskip

\textbf{Outline of the paper.} The remainder of this paper is organized as follows. In Section~\ref{sec:preliminaries}, we introduce the necessary notation, collect auxiliary results on minors, and recall the generalized symmetric convexity notions used throughout, including the relevant definitions of hulls and envelopes together with some of their basic properties. 
Section~\ref{sec:functionsenvelopes} then gives a characterization of symmetric polyconvex functions via
a Jensen-type inequality in Theorem~\ref{theo:charfunctions23}, which in
particular yields an intrinsic representation of symmetric polyconvex envelopes.
In Section~\ref{sec:4}, we turn to symmetric polyconvex hulls of compact sets and prove
our main theoretical result, Theorem~\ref{carasympol3d}, which establishes the
Carath\'eodory-type formula \eqref{Kspc_intro}.
Section~\ref{sec:5} applies these results, beginning in Section~\ref{sec:application1} with a discussion of hulls of compact sets with few symmetrized rank-one connections,
including the sets arising in the two- and three-well problems. 
 Finally, in Section~\ref{sec:T3}, we show how our characterization can be used to determine the symmetric polyconvex hulls of a standard class of $T_3$-structures. 

\section{Preliminaries and technical tools} \label{sec:preliminaries}

Before turning to the characterization of symmetric polyconvex functions
and sets, and of the corresponding envelopes and hulls, we collect
notation, technical tools and preliminary results.

\subsection{Notation and terminology}\label{sec:notation}

Throughout this paper, $N$ 
and $d$ denote positive integers; mostly, we consider the cases $d=2$ and $d=3$.
Vectors in $\R^d$ are usually understood as column vectors, unless stated otherwise. By $e_i$ with $i\in \{1, \ldots, d\}$, we denote the standard unit vectors in $\R^d$. 

Let $\mathbb{R}^{d\times d}$ be the space of real $(d\times d)$-matrices. For $F\in \R^{d\times d}$, we write $F^T$ for its transpose and $\operatorname{tr}(F)$ for its trace.  The determinant of $F$ is denoted by $\det F$, and $\cof F$ stands for its cofactor matrix, which coincides with transpose of its adjugate. 
We equip $\mathbb{R}^{d\times d}$ with the inner product 
$$F : G= \operatorname{tr}(F^T G) \quad \text{for $F,G\in\mathbb{R}^{d\times d}$},$$
whose associated Frobenius norm is given by $|F|= \sqrt{F:F}$ for $F\in \R^{d\times d}$. For two different matrices $F, G\in \R^{d\times d}$, the line segment $\{\lambda F+(1-\lambda)G:\lambda\in [0,1]\}$ is denoted by $[F, G]$. 
 Let $\Ibb_d$ be the identity matrix in $\R^{d\times d}$. 
Given vectors $v,w\in\R^d$, their tensor product is defined by
\[
v\otimes w := vw^T \in \R^{d\times d},
\]
with $w^T$ the transpose of $w$. 

Moreover, we introduce the vector of minors  of a matrix $F \in \mathbb{R}^{d\times d}$ as $T(F) \in \mathbb{R}^{\tau(d)}$, where $\tau(d)$ is its dimension; in particular, for $d=2$ one has
$
T(F) = (F, \det F) \in \mathbb{R}^{5},
$
while for $d=3$ it holds that
$
T(F) = (F, \cof F, \det F) \in \mathbb{R}^{19}, 
$
hence, $\tau(2)=5$ and $\tau(3)=19$. To refer only to the second-order minors, we write $M(F)$, i.e., 
\begin{align}\label{def:M23}
M(F)=\det F \ \text{ if $d=2$} \quad \text{ and }\quad  M(F) = \cof F \ \text{ if $d=3$.}
\end{align}

Let $\Scald$ be the subspace of symmetric matrices in $\mathbb{R}^{d\times d}$ and $\Rskew^{d\times d}$ the subspace of skew-symmetric matrices. We denote by $F^s\in \Scald$ the symmetric part of a matrix $F \in \mathbb{R}^{d\times d}$ and by $F^a\in \R^{d\times d}_{\rm skew}$ its skew-symmetric part, so that $$F = F^s + F^a.$$ 
The orthogonal projection onto $\Scald$ is given by $\pi_d:\R^{d\times d}\to \Scald$, that is,
\[
\pi_d(F) = F^s \quad \text{for all } F \in \mathbb{R}^{d \times d},
\]
and $\pi_d(E)$ for a set $E\subset \R^{d\times d}$ stands for the set of symmetric parts of the elements of $E$. 

For $\eps \in \Scald$, the second-order minors satisfy
$M(\eps)\in \R^{m(d)\times m(d)}_{\text{sym}}$ with $m(d)=\frac{d(d-1)}{2}$; in particular, $m(2)=1$ and $m(3)=3$, cf.~\eqref{def:M23}.
 Another quantity frequently used later is the number of degrees of freedom of first- and second-order minors of symmetric matrices, that is, \
\begin{align}\label{rho}
\rho (d)= \frac{d(d+1)}{2} + \frac{m(d)(m(d)+1)}{2},
\end{align}
specifically $\rho(2)=4$ and $\rho(3) = 12$. 
The relation $\alpha\ge\beta$ between symmetric matrices
$\alpha,\beta\in\Scalmd$ refers to the Loewner order, that is, $\alpha-\beta$ is positive
semidefinite, analogously, $\alpha\le\beta$
means that $\alpha-\beta$ is negative semidefinite. The cone of positive semidefinite matrices in $\Scalmd$
is denoted by $\R^{m(d)\times m(d)}_+$; for $d=2$, where $m(2)=1$, the relation reduces to the usual order on $\R$ and the cone to $[0,\infty)$.

Further, the symmetrized tensor product of two vectors $v, w\in \R^d$ is given by
\[
v\odot w := \frac12\bigl(v\otimes w + w\otimes v\bigr) \in \Scald.
\]
Two matrices $\epsilon$ and $\mu$ in $\Scald$ are said to be compatible if there exist two vectors $v, w \in \R^d$ such that
\begin{align}\label{compat}
\epsilon - \mu = v\odot w,
\end{align}
otherwise $\epsilon$ and $\mu$ are incompatible. If $v$ and $w$ in~\eqref{compat} can be chosen parallel, which is the case when $\rank(\eps-\mu)\leq 1$, one calls $\eps$ and $\mu$ rank-one compatible.

\color{black}For $v\in \R^{m(d)}$, that is, $v\in \R$ for $d=2$ and $v=(v_1, v_2, v_3)\in \R^3$ for $d=3$, we introduce the skew-symmetric matrix $\text{Skew}(v)\in \R^{d\times d}_{\rm skew}$ whose entries correspond to the components of $v$, precisely, 
\begin{align}\label{skewmatrix}
\text{\rm Skew}(v)=\begin{pmatrix} 0 & -v \\ v & 0 \end{pmatrix} \qquad \text{and} \qquad \text{Skew}(v)=\begin{pmatrix} 0 & v_3 & -v_2 \\ -v_3 & 0 & v_1 \\ v_2 & -v_1 & 0 \end{pmatrix}
\end{align} 
in the cases $d=2$ and $d=3$, respectively.

Finally, let us fix some more notation for sets and functions that will be used throughout.
As notation for the convex hull of a set $E\subset \R^{d\times d}$, we write $E^{\rm co}$, and 
 $\chi_E$ denotes the indicator function of $E$, i.e., $\chi_E(x)=0$ if $x\in E$ and $\chi_E(x)=\infty$ otherwise.
 Sums of subsets of a linear space are to be understood in the sense of Minkowski sums, that is, $A+B=\{a+b: a\in A, b\in B\}$.
A convex function $h:\Scalmd\to\R$ is called nonincreasing if its
subdifferential at every point consists of negative semidefinite
matrices, and a convex function
$g:\Scald\times\Scalmd\to\R$ is called nonincreasing in the second
variable if $g(\eps,\cdot)$ is nonincreasing for every $\eps\in\Scald$.

\subsection{Tools for working with minors}
 We recall here some basic properties of determinants and cofactors of matrices in $\R^{d\times d}$, and collect some technical tools that will be used throughout.
 
 In general dimension $d\geq 2$, Cramer's rule, see e.g.~\cite[(0.8.2.1)]{Horn}, states that 
 \begin{align*}
(\det F)\,\Ibb_d = F(\cof F)^T \quad \text{for all $F\in \R^{d\times d}$.}
\end{align*} 
\color{black}
Note further that for $F, G\in \R^{d\times d}$,
\begin{align}\label{cofproduct}
\cof (FG)=(\cof F)(\cof G) \quad \text{and} \quad 
\cof(F^T) =(\cof F)^T. 
\end{align}

As for results on minors of sums of matrices, we observe that, in  $3$d, the determinant satisfies 
\begin{align}\label{matrixformulaAB_3d}
\det(F+G)=\det F+\cof F:G+F:\cof G+\det G. 
\end{align} 
for $F, G\in \R^{3\times 3}$, see e.g.~\cite[(0.8.12.3)]{Horn}. 
For the minors of second order, it holds in dimensions $d\in \{2,3\}$ that 
\begin{align}\label{formula:minorsF+G}
M(F+G) = M(F)+M(G) + A(F, G)
\end{align}
for all $F, G\in \R^{d\times d}$, where $A:\R^{d\times d}\times \R^{d\times d}\to \R^{m(d)\times m(d)}$ is a symmetric bilinear map. Specifically, for $d=2$, when $M=\det$, we have  
\begin{align}\label{formula:minorsF+GA2d} A(F, G) = \cof F: G=\cof G:F\in \R \qquad \text{ for $F, G\in \R^{2\times 2}$}; 
\end{align} for $d=3$, with $M=\cof$, one obtains
$A:\R^{3\times 3}\times \R^{3\times 3}\to \R^{3\times 3}$  whose components $A_{i, j}$ with $i, j\in \{1,2,3\}$ are given by 
\begin{align*} 
A_{ij}(F,G)=(-1)^{i+j}\cof(F^{ij}): G^{ij}=(-1)^{i+j}\cof(G^{ij}):  F^{ij},
\end{align*}
where $X^{ij}$ denotes the $(2\times 2)$-submatrix of $X\in\R^{3\times 3}$ obtained by deleting the $i$th row and the $j$th column.

In $2$d, one has for any $F\in \R^{2\times 2}$ that 
\begin{align}\label{detFsFa}
\det F=\det(F^s+F^a) = \det F^s + \det F^a,
\end{align}
while in $3$d, the cofactor interacts with the symmetric-skew decomposition in the following way: For any $F\in \R^{3\times 3}$, one has $\cof F^s, \cof F^a \in \Scalthree$, and 
\begin{align}\label{cofFsOLD}
(\cof F)^s =  \cof F^s + \cof F^a \quad \text{and} \quad (\cof F)^a = A(F^s, F^a);
\end{align}
the latter follows in view of the second identity in~\eqref{cofproduct} and~\eqref{formula:minorsF+G} 
from 
\begin{align*}
(\cof F)^a &= \tfrac{1}{2}(\cof F-(\cof F)^T) = \tfrac{1}{2}(\cof F- \cof (F^T)) = \tfrac{1}{2}(\cof (F^s+F^a) - \cof(F^s-F^a))
\\ & = \tfrac{1}{2}\left( A(F^s, F^a) - A(F^s, -F^a)\right) = A(F^s, F^a).
\end{align*}

Moreover, considering the matrix ${\rm Skew}(v)\in \R^{d\times d}_{\rm skew}$ for $v\in \R^{m(d)}$ with $d\in \{2,3\}$ as introduced in~\eqref{skewmatrix}, we observe that its second-order minors are given by
\begin{align}\label{cofSkew}
M(\text{\rm Skew}(v))=v\otimes v \quad \text{for $v\in \R^{m(d)}$,} 
\end{align}
noting that for $d=2$, we interpret $v\otimes v=v^2$. \smallskip

 Next, we present two lemmas involving second-order minors that will serve as useful tools in the following. 
\begin{lemma}\label{lem:id_cof2} 
Let $F_i\in \R^{d\times d}$, $d\in \{2,3\}$, and $\lambda_i\in[0,1]$ for $i=1, \ldots, N$ such that $\sum_{i=1}^N\lambda_i=1$, and set $\overline{F}=\sum_{i=1}^N \lambda_i F_i$. 
Then,
\begin{align}\label{id_cof2}
M (\overline{F})-\sum_{i=1}^N\lambda_iM(F_i) =
-\sum_{1\leq i< j\leq N}\lambda_i \lambda_j M (F_i-F_j). \color{black}
\end{align}

Moreover, if the matrices $F_i$ are all skew-symmetric, then
\begin{align}\label{id_cof2skew}
M (\overline{F})-\sum_{i=1}^N\lambda_i M(F_i) \leq 0.
\end{align}
\end{lemma}
\begin{proof}
We observe first that with the bilinear map $A:\R^{d\times d}\times \R^{d\times d}\to \R^{m(d)\times m(d)}$ introduced in~\eqref{formula:minorsF+G},  
one can conclude iteratively 
that 
\begin{align*}
M(\overline{F})=\sum_{i=1}^N\lambda_i^2M( F_i)+\sum_{1\leq i< j\leq N}\lambda_i\lambda_jA(F_i,F_j).
\end{align*} 
Then a straightforward calculation gives 
\begin{align*}
M(\overline{F})-\sum_{i=1}^N\lambda_i M(F_i)
&
=\sum_{i=1}^N\lambda_i(\lambda_i-1) M(F_i)+\sum_{1\leq i< j\leq N}\lambda_i\lambda_jA(F_i,F_j) \\ &
 =\sum_{i=1}^N\lambda_i\Bigl(-\sum_{j\neq i}\lambda_j\Bigr)M( F_i)+\sum_{1\leq i< j\leq N}\lambda_i\lambda_jA(F_i,F_j) \\
& = -\sum_{1\leq i< j\leq N}\lambda_i\lambda_j\bigl( M(F_i)+M(F_j)-A(F_i,F_j)\bigr)
=-\sum_{1\leq i< j\leq N}\lambda_i\lambda_j M(F_i-F_j),
\end{align*}
where the last identity uses again~\eqref{formula:minorsF+G}, along with $M(F)=M(-F)$  for all $F\in \R^{d\times d}$. This yields~\eqref{id_cof2}. 

As for~\eqref{id_cof2skew}, since $F_i\in \R^{d\times d}_{\rm skew}$, we find in view of~\eqref{skewmatrix} and~\eqref{cofSkew} that there are $v_{i, j}\in \R^{m(d)}$ with $F_i-F_j=\text{Skew}(v_{i, j})$ and $M(F_i-F_j)=v_{i, j}\otimes v_{i, j}$ for $i, j=1, \ldots, N$ with $i<j$. Consequently,
\begin{align*}
M(\overline{F}) - \sum_{i=1}^{N}\lambda_i M(F_i) = - \sum_{1\leq i < j\leq N}\lambda_i \lambda_j M(F_i-F_j) = - \sum_{1\leq i < j\leq N}\lambda_i \lambda_j (v_{i, j}\otimes v_{i, j}),
\end{align*}
which is negative semidefinite. 
\end{proof} 

The next lemma recalls a useful invariance property of the vector of minors. Although this fact is standard (see, e.g., \cite{Dac08}), we nevertheless include a proof for the reader's convenience. 
\begin{lemma}[Invariance property]\label{lem:invariance}
 Let $F_i\in \R^{d\times d}$, $d\in\{2,3\}$, and $\lambda_i\in [0,1]$ for $i=1, \ldots, N$ with $\sum_{i=1}^N \lambda_i=1$, and set $\overline{F} = \sum_{i=1}^N\lambda_i F_i$. 
If
\begin{align}\label{eq:invariance_ass}
 T(\overline F) = \sum_{i=1}^N\lambda_i T( F_i),
\end{align}
then it holds for any $G\in \R^{d\times d}$ that
\begin{align*}
T(\overline{F} + G) = \sum_{i=1}^N \lambda_i T(F_i +G). 
\end{align*}
\end{lemma}

\begin{proof}
For $2$d and the cofactor in $3$d, the statement is an immediate consequence of Lemma~\ref{lem:id_cof2}. It remains to consider determinants for $d=3$. Indeed, we calculate in view of~\eqref{eq:invariance_ass} and~\eqref{matrixformulaAB_3d} that
\begin{align*}
\det(\overline{F} + G) &= \det \overline{F} + \cof\overline{F}:G +\overline{F}:\cof G + \det G\\ & =\sum_{i=1}^N
\lambda_i\det F_i  + \sum_{i=1}^N \lambda_i \cof F_i :G + \sum_{i=1}^N \lambda_i F_i: \cof G + \sum_{i=1}^N \lambda_i \det G \\ &=
\sum_{i=1}^N \lambda_i \bigl(\det F_i +\cof F_i :G + F_i:\cof G\ + \det G \bigr) =\sum_{i=1}^N \lambda_i\det(F_i+G).
\end{align*}
\end{proof}
\color{black}

%
%
%

\subsection{Definitions and properties of generalized symmetric convexity }\label{sec:definitions_gsc}
 In the following, we use the definitions of polyconvex functions and sets, as well as of polyconvex envelopes and hulls, as introduced in~\cite{Dac08}, noting that the concept of polyconvexity goes back to~\cite{Bal77}. 

Let us recall that a function $f:\R^{d\times d}\to \R$ \color{black} is called polyconvex (pc) if it is a convex function of its minors, precisely, if there exists $g:\R^{\tau(d)}\to \R$ convex with 
\begin{align*}
f(F)=g(T(F)) \quad \text{ for $F\in \R^{d\times d}$,}
\end{align*}
where $T(F)\in \R^{\tau(d)}$ is the vector of minors of $F$.  
The polyconvex envelope of a function $f:\R^{d\times d}\to \R$ is defined as the largest polyconvex function below $f$, and is denoted by $f^{\rm pc}$. 
Definitions of other generalized convexity notions, in particular, quasiconvexity (qc), rank-one convexity (rc) and lamination convexity (lc), and of the associated envelopes 
can be found in~\cite[Sections~5, 6]{Dac08} as well; we refer to this standard reference also for further background and for the relations among these notions. 

For a set $E\subset \R^{d\times d}$, we consider the polyconvex hull defined as 
\begin{align}\label{def:Apc}
E^{\rm pc} := 
\Bigl\{F\in \R^{d\times d}\, : \, f(F)\le\sup_{G \in E}f(G) \text{ for any $f:\R^{d\times d}\to\R$ polyconvex}\Bigr\},
\end{align}
see~\cite[Section~7]{Dac08}, and say that  $E$ is polyconvex if $E=E^{\rm pc}$. The terminology extends analogously for the other convexity notions. 

 Based on the standard notion of polyconvexity, we work with the corresponding analogue in the symmetrized setting, following \cite{BKS19}.
Note that $\pi_d$ denotes the orthogonal projection onto $\Scald$. 

\begin{definition}[Symmetric polyconvex functions and evelopes]\label{def:fspc}
A function $f:\Scald\to \R$ is symmetric polyconvex (spc) if 
\begin{align*}
f\circ \pi_d :\R^{d\times d}\to \R, 
\end{align*} 
is polyconvex.

The symmetric polyconvex envelope of $f$, denoted by $f^{\rm spc}$, is defined as the supremum of all symmetric polyconvex functions bounded from above by $f$. 
\end{definition}

We recall the following useful characterization of symmetric polyconvex functions involving only symmetric matrices, which was established by the authors in~\cite{BKS19}. 
\begin{theorem}[Characterization of symmetric polyconvexity {\cite[Theorems~4.1, 5.1]{BKS19}}]\label{oldcharacterization}
 Let $d\in \{2,3\}$. 
A function  $f:\Scald\to\R$ is symmetric polyconvex if and only if  there exists a convex function $g:\Scald\times \R^{m(d)\times m(d)}_{\rm sym} \to \R$
 that is nonincreasing with respect to the second variable and satisfies
 \begin{equation}\label{representation}
f(\eps) = g(\eps, M(\eps)) \quad \text{for all } \eps\in \Scald.
\end{equation}
\end{theorem}
\color{black}

Analogously to Definition~\ref{def:fspc}, one can introduce the other symmetric  convexity notions,  
which are accordingly called symmetric convexity (sco), symmetric quasiconvexity (sqc), symmetric rank-one convexity (src), and symmetric lamination convexity (slc); since classical convexity is equivalent to symmetric convexity, we always use (co) in place of (sco).\color{black}

For every $f:\Scald\to \R$, the following implications carry immediately over from the nonsymmetric case (see e.g.~\cite[Section~2]{BKS19} in combination with~\cite[Chapter~5]{Dac08}):
 \begin{align}\label{implication_fconvex_1}
\text{$f$ is co \ $\Rightarrow$ \  $f$ is spc  \  $\Rightarrow$ \  $f$ is sqc  $\Rightarrow$ \ $f$ is src \ $\Rightarrow$ \ $f$ is slc. }
 \end{align} 
For any $f:\Scald\to \R$, the corresponding envelopes are denoted by $f^{\rm co}, f^{\rm sqc}, f^{\rm src}, f^{\rm slc}$, with the above implications implying that 
$$f^{\rm co}\leq  f^{\rm spc}\leq f^{\rm sqc}\leq f^{\rm src}\leq f^{\rm slc}. $$ 

In the next proposition, we show that the symmetric polyconvex envelope of a function coincides with the classical polyconvex envelope of its symmetric extension. We note that this result implies in particular that taking the polyconvex envelope of functions $f:\R^{d\times d}\to\R$ preserves invariance under skew-symmetric perturbations. 
\begin{proposition}[Symmetric polyconvex envelopes]\label{prop:envelopes2} 
Let $d\in \{2,3\}$. For $f: \Scald\to \R$ bounded from below by a symmetric polyconvex function, it holds that
\begin{align}\label{fspc_formula}
 f^{\rm spc} \circ \pi_d= (f\circ \pi_d)^{\rm pc} \circ \pi_d =  (f\circ \pi_d)^{\rm pc}, 
 \end{align}
 and hence, $f^{\rm spc} = (f\circ \pi_d)^{\rm pc}|_{\Scald}$. 
\end{proposition}

\begin{proof} We start by showing that for all $F, G\in \R^{d\times d}$ with $F^s=G^s$ it holds
\begin{align}\label{aux_id}
(f\circ \pi_d)^{\rm pc}(F)=(f\circ \pi_d)^{\rm pc}(G),
\end{align}
which immediately implies the second identity in~\eqref{fspc_formula}. 

To this end, let \(F,G\in\mathbb R^{d\times d}\) satisfy \(F^s=G^s\) and fix \(\delta>0\). Since, by assumption, $f\circ \pi_d$ is bounded from below by a polyconvex function, we find as a consequence of the Carath\'eodory formula~\eqref{fpc_classical} for polyconvex envelopes, see~\cite[Theorem~6.8]{Dac08}, that 
there exist matrices \(F_i\in \R^{d\times d}\) and coefficients \(\lambda_i \in [0,1]\) with $i=1, \ldots, \tau(d)+1$ such that 
\[
\sum_{i=1}^{\tau(d)+1} \lambda_i=1, \quad T(F)=\sum_{i=1}^{\tau(d)+1} \lambda_iT(F_i), 
\]
and
\begin{align}\label{eq271}
(f\circ \pi_d)^{\rm pc}(F)\ge \sum_{i=1}^{\tau(d)+1}\lambda_i  (f\circ \pi_d)(F_i)-\delta.
\end{align}
Moreover, by setting
\[
G_i:=F_i+G-F \quad \text{ for } i=1, \ldots, \tau(d)+1,
\]
that is, each \(G_i\) is obtained from \(F_i\) by adding the same matrix \(G-F\), we deduce from Lemma~\ref{lem:invariance} that
\begin{align*}
T(G) = T\Bigl(\sum_{i=1}^{\tau(d)+1}\lambda_i G_i\Bigr) & =  T\Bigl(\sum_{i=1}^{\tau(d)+1}\lambda_i F_i  +G-F\Bigr) \\ &=\sum_{i=1}^{\tau(d)+1}\lambda_iT(F_i+G-F) =\sum_{i=1}^{\tau(d)+1}\lambda_iT(G_i),
\end{align*}
where we have used $F=\sum_{i=1}^{\tau(d)+1} \lambda_i F_i$ and $\sum_{i=1}^{\tau(d)+1} \lambda_i=1$. 
By the polyconvexity of $(f\circ \pi_d)^{\rm pc}$, the characterization in \cite[Theorem~5.6]{Dac08} then yields 
\begin{align}\label{eq272}
 (f\circ \pi_d)^{\rm pc}(G)\le  \sum_{i=1}^{\tau(d)+1}\lambda_i (f\circ \pi_d)^{\rm pc}(G_i)\leq   \sum_{i=1}^{\tau(d)+1}\lambda_i (f\circ \pi_d)(G_i).
\end{align}
Since \(F^s=G^s\) implies $G_i^s=(F_i+G-F)^s=F_i^s$ for all $i=1, \ldots, \tau(d)+1$, combining~\eqref{eq271} and~\eqref{eq272} gives
\[
 (f\circ \pi_d)^{\rm pc}(G)\le \sum_{i=1}^{\tau(d)+1}\lambda_i f(G_i^s)
=\sum_{i=1}^{\tau(d)+1}\lambda_i f(F_i^s)
\le  (f\circ \pi_d)^{\rm pc}(F)+\delta.
\]
As $\delta>0$ was arbitrary, we obtain $(f\circ \pi_d)^{\rm pc}(G)\le (f\circ\pi_d)^{\rm pc}(F).$ Interchanging the roles of \(F\) and \(G\) analogously shows the reverse inequality, which concludes the proof of~\eqref{aux_id}.

To establish the first part of~\eqref{fspc_formula}, we observe first that $f^{\rm spc}\circ \pi_d$ is polyconvex by definition and lies below $f\circ \pi_d$, hence, $f^{\rm spc}\circ\pi_d\leq (f\circ \pi_d)^{\rm pc}$. 

The second equality in~\eqref{fspc_formula}, already proven above, implies that $(f\circ \pi_d)^{\rm pc}$ is indeed symmetric polyconvex, and therefore $f^{\rm spc}\geq (f\circ \pi_d)^{\rm pc}$, which finishes the proof.
\end{proof}

The previous proposition immediately implies the following Carath\'eodory-type formula for the symmetric polyconvex envelope of $f$. However, the drawback is that it involves convex combinations of all matrices in $\R^{d\times d}$, so in particular those with nontrivial skew-symmetric part. For an improved result, see Corollary~\ref{cor:fspc} below. 
\begin{remark}\label{rem:fspc} As an immediate consequence of~Proposition~\ref{prop:envelopes2} and the representation formula~\eqref{fspc_formula} for polyconvex envelopes, 
we have for any $f:\Scald\to \R$ bounded from below by a symmetric polyconvex function, that
\begin{align*}
f^{\rm spc}(\eps) =\inf \Bigl\{\sum_{j=1}^{\tau(d)+1} \lambda_j f(F_j^s):  \lambda_j\in [0, 1], \sum_{j=1}^{\tau(d)+1} \lambda_j=1, F_j\in \R^{d\times d}, \sum_{j=1}^{\tau(d)+1}\lambda_j T(F_j) = T(\eps)\Bigr\} 
\end{align*}
for $\eps\in \Scald$. 
\end{remark}

In analogy to~\eqref{def:Apc}, we also introduce the symmetric polyconvex hull of $E\subset \Scald$ as
\begin{align}\label{Espc_def}
{E}^{\rm spc} := 
\Bigl\{\eps\in \Scald\, : \, f(\eps)\le\sup_{\mu\in E}f(\mu) \text{ for any $f:\Scald\to\R$  symmetric polyconvex}\Bigr\},
\end{align} 
and denote the other generalized convex hulls of $E$ accordingly by $E^{\rm co}, E^{\rm sqc}, E^{\rm src}, E^{\rm slc}$. In view of~\eqref{implication_fconvex_1}, they satisfy 
 \begin{align}\label{inclusion_hulls}
 E^{\rm slc}\subset E^{\rm src}\subset E^{\rm sqc}\subset E^{\rm spc}\subset E^{\rm co}.
 \end{align} 
Moreover, we call a set $E$ symmetric polyconvex, if it coincides with its symmetric polyconvex hull as defined in~\eqref{Espc_def}, and similarly, for the other generalized symmetric convexity notions. We study this further in Section~\ref{sec:4}.

\section{Jensen-type characterization of symmetric polyconvex functions}\label{sec:functionsenvelopes}

In this section, we characterize symmetric polyconvex functions in the 2d and 3d cases via a Jensen-type inequality
in the spirit of~\cite[Theorem~5.6]{Dac08}.  
 Our result hinges on a convexity inequality subject to a positive semidefiniteness condition on the second-order minors. Thus, it does not rely on choosing a suitable convex representation function as in  Theorem~\ref{oldcharacterization}. 

\begin{theorem}[Characterization via Jensen-type inequality]\label{theo:charfunctions23}
Let $d\in \{2,3\}$. A function $f:\Scald\to\R$ is symmetric polyconvex if and only if the following two conditions hold:

\begin{itemize}
\item[$(i)$] 
$f$ is bounded from below by a symmetric polyconvex function $l:\Scald\to \R$. 

\item[$(ii)$] for some $N\in \N$ with $N\geq \rho(d)+1$ and for all $\lambda_i\in[0,1]$ and $\eps_i\in \Scald$ with $i=1, \ldots,  N$ satisfying 
\begin{align}\label{prop11}\sum_{i=1}^{N}\lambda_i=1 \quad \text{and}\quad M\Bigl(\sum_{i=1}^{N}\lambda_i\eps_i\Bigr)\ge\sum_{i=1}^{N}\lambda_iM(\eps_i),
\end{align} one has that
\begin{align*}
f\Bigl(\sum_{i=1}^{N}\lambda_i\eps_i\Bigr)\le\sum_{i=1}^{N}\lambda_if(\eps_i).
\end{align*}
\end{itemize}
\end{theorem}

\begin{proof} 
\textit{Step~1: ``$\Rightarrow$''.} Assume that $f$ is symmetric polyconvex. Since $(i)$ is trivially satisfied, it remains to prove $(ii)$. 
By the characterization result in Theorem~\ref{oldcharacterization}, there exists a convex function $g:\Scald\times \Scalmd\to\R$, nonincreasing in the second variable, such that 
\begin{align}\label{repres41}
f(\eps)=g(\eps,M(\eps))\quad  \text{for all $\eps\in \Scald$}.
\end{align}

Let $\eps_i\in\Scald$ and $\lambda_i\in[0,1]$ for $i=1,2,\dots, N$ satisfy~\eqref{prop11} and set $\overline{\eps}:=\sum_{i=1}^{N}\lambda_i\eps_i$. Due to the convexity of $g$, we then infer 
\begin{align*}
\sum_{i=1}^{N}\lambda_if(\eps_i)=\sum_{i=1}^{N}\lambda_ig(\eps_i, M(\eps_i))\ge 
g\Bigl(\overline{\eps},\sum_{i=1}^{N}\lambda_i M(\eps_i)\Bigr).
\end{align*}
In view of the monotonicity properties of $g$ in the second variable, there is a negative semidefinite $(m(d)\times m(d))$-matrix (nonpositive real number in the case $d=2$) $B_2$ 
such that 
\begin{align}\label{ineq_pol}
\sum_{i=1}^{N} \lambda_i f(\eps_i) \ge
g(\overline{\eps}, M(\overline{\eps})) + B_2:\Bigl( \sum_{i=1}^{N}\lambda_i M(\eps_i)  - M(\overline{\eps}) \Bigr).
\end{align} 
Since  $M(\overline{\eps})-\sum_{i=1}^{N}\lambda_i M(\eps_i) \geq 0$
by assumption, 
 the last term in~\eqref{ineq_pol} is nonnegative as the Frobenius inner product of two negative semidefinite matrices (two nonpositive real numbers for $d=2$). This yields
\begin{align*}
\sum_{i=1}^{N}\lambda_if(\eps_i)&
\ge g(\overline{\eps},M(\overline{\eps}))=f(\overline{\eps}),
\end{align*}
which proves $(ii)$. \smallskip

\textit{Step~2: ``$\Leftarrow$''.} Conversely, let $f$ satisfy $(i)$ and $(ii)$. 
 We will establish that $f\circ \pi_d$ is polyconvex, using the well-known representation in~\cite[Theorem~5.6]{Dac08}. 
Observe first that, by $(i)$, the function $l\circ \pi_d$ is a polyconvex lower bound on $f\circ \pi_d$, cf.~Definition~\ref{def:fspc}. 
Next, take any $\lambda_j\in[0,1]$ and $F_j\in\R^{d\times d}$ for $j=1,2,\dots,\tau(d)+1$ such that 
\begin{align}\label{minors_step2}
\sum_{j=1}^{\tau(d)+1}\lambda_j=1 \quad \text{and} \quad T(\overline{F})=\sum_{j=1}^{\tau(d)+1}\lambda_j T(F_j), 
\end{align} 
where $\overline{F}:=\sum_{j=1}^{\tau(d)+1} \lambda_j F_j$. We need to show that 
\begin{align}\label{toshow}
(f\circ\pi_d)(\overline{F}) \leq \sum_{j=1}^{\tau(d)+1}\lambda_j (f\circ\pi_d)(F_j).
\end{align}

To this end, we use 
the following terminology: A function $f:\Scald\to \R$ is said to have the property $(C_N)$ with $N\in \N$  if 
for all $\lambda_i\in[0,1]$ and $\eps_i\in \Scald$ with $i=1, \ldots,  N$ 
 it holds that 
$$ \sum_{i=1}^{N}\lambda_i=1 \  \text{and} \  M\Bigl(\sum_{i=1}^{N}\lambda_i\eps_i\Bigr)\ge\sum_{i=1}^{N}\lambda_i M(\eps_i) \quad  \Longrightarrow \quad f\Bigl(\sum_{i=1}^{N}\lambda_i\eps_i\Bigr)\le\sum_{i=1}^{N}\lambda_i f(\eps_i).$$
Our further strategy proceeds in two steps. We first prove~\eqref{toshow} under the assumption that $f$ satisfies $(C_{\rho(d)+2})$, and then show that $(C_{\rho(d)+2})$ is equivalent to $(C_{\rho(d)+1})$. Consequently, the stated implication holds automatically under any of the stronger assumptions $(C_N)$ with $N\geq \rho(d)+1$. \smallskip 

\textit{Step~2a.} Suppose that $f$ satisfies $(C_{\rho(d)+2})$. 
We observe that
\begin{align}\label{cof56}
M(\overline{F}^s)-\sum_{j=1}^{\tau(d)+1}\lambda_j M(F_j^s)\ge 0. 
\end{align}
Indeed, this follows in view of~\eqref{detFsFa},~\eqref{cofFsOLD},~\eqref{minors_step2} and~\eqref{id_cof2skew} from
\begin{align*}
M(\overline{F}^s) -\sum_{j=1}^{\tau(d)+1}\lambda_j M(F_j^s)&=M(\overline{F})^s-M(\overline{F}^a) -\sum_{j=1}^{\tau(d)+1}\lambda_j M( F_j^s)\\&=\sum_{j=1}^{\tau(d)+1}\lambda_j M(F_j)^s-M\Bigl(\sum_{j=1}^{\tau(d)+1}\lambda_j F_j^a\Bigr) -\sum_{j=1}^{\tau(d)+1}\lambda_j M(F_j^s)\\&=
\sum_{j=1}^{\tau(d)+1}\lambda_j M(F_j^a)- M\Bigl(\sum_{j=1}^{\tau(d)+1}\lambda_j F_j^a\Bigr) \geq 0. 
\end{align*}
Considering that the vectors $\bigl(F_j^s, M(F_j^s), f(F_j^s)\bigr)$ for $j=1, \ldots, \tau(d)+1$ are elements of $\R^{\rho(d)+1}$, one can express any of their convex combinations by using only $\rho(d)+2$ of them. Precisely, by Carath\'eodory's theorem, we find coefficients $\nu_k\in [0,1]$ and matrices $F_{j_k}$ with $k=1, \ldots, \rho(d)+2$ such that $\sum_{k=1}^{\rho(d)+2} \nu_k=1$ and
\begin{align}\label{identity98}
\sum_{j=1}^{\tau(d)+1} \lambda_j\bigl(F_j^s, M(F_j^s), f(F_j^s)\bigr) = \sum_{k=1}^{\rho(d)+2} \nu_k \bigl(F_{j_k}^s, M(F_{j_k}^s), f(F_{j_k}^s)\bigr).
\end{align}
Applying this identity to~\eqref{cof56}, we obtain
\begin{align*}
M\Bigl(\sum_{k=1}^{\rho(d)+2} \nu_k F_{j_k}^s\Bigr)-\sum_{k=1}^{\rho(d)+2}\nu_k M(F_{j_k}^s)\ge 0,
\end{align*}
and we conclude from $(C_{\rho(d)+2})$ in combination with~\eqref{identity98} that
\begin{align*}
(f\circ \pi_d)(\overline{F})=f(\overline{F}^s)=f\Bigl(\sum_{k=1}^{\rho(d)+2}\nu_kF^s_{j_k}\Bigr)\le\sum_{k=1}^{\rho(d)+2}\nu_k f(F^s_{j_k}) =\sum_{j=1}^{\tau(d)+1}\lambda_j f(F^s_{j}) = \sum_{j=1}^{\tau(d)+1}\lambda_j(f\circ \pi_d)(F_{j}),
\end{align*}
which implies~\eqref{toshow}. \smallskip

\textit{Step~2b.} Regarding the equivalence of $(C_{\rho(d)+1})$ and $(C_{\rho(d)+2})$,
one implication is trivial. The other follows by adapting the classical
arguments in~\cite[Theorem~5.6, Step~2]{Dac08} to symmetric matrices,
with the full vector of minors replaced by its natural symmetric
analogue, that is, the matrix entries together with the second-order
minors.

 Letting $\lambda_k\in[0,1]$ with $\sum_{k=1}^{\rho(d)+2}\lambda_k=1$ and
$\eps_k\in\Scald$ for $k=1,\ldots,\rho(d)+2$, we then obtain that there
are $\theta_k\in[0,1]$ with $\theta_k=0$ for at least one
$k\in\{1,\ldots,\rho(d)+2\}$ such that $\sum_{k=1}^{\rho(d)+2}\theta_k=1$,
\begin{align*}
\sum_{k=1}^{\rho(d)+2}\theta_k\bigl(\eps_k,M(\eps_k)\bigr)
=\sum_{k=1}^{\rho(d)+2}\lambda_k\bigl(\eps_k,M(\eps_k)\bigr)
\quad\text{and}\quad
\sum_{k=1}^{\rho(d)+2}\theta_k f(\eps_k)\le\sum_{k=1}^{\rho(d)+2}\lambda_k f(\eps_k),
\end{align*}
which allows us to deduce $(C_{\rho(d)+2})$ from $(C_{\rho(d)+1})$.
\end{proof}

\begin{remark} Whether $\rho(d)+1$ is the minimal number of matrices required in
Theorem~\ref{theo:charfunctions23} remains to be investigated; cf.\ also the
forthcoming work~\cite{GK26}.
\end{remark}

As a consequence of~Theorem~\ref{theo:charfunctions23}, one obtains a Carath\'eodory-type representation formula for the symmetric polyconvex envelope of a function $f: \Scald
\to \R$. 
The proof is analogous to the argument in \cite[Theorem~6.8]{Dac08} for the classical polyconvex envelope, with the equality constraints on minors replaced, in our symmetric setting, by an inequality constraint on the second-order minors.
We note that the characterization of $f^{\rm spc}$ below was obtained
in parallel, under slightly stronger assumptions, 
in forthcoming work \cite{GK26}, using a different proof based on a
Legendre-type representation of the symmetric polyconvex envelope.

\begin{corollary}[Carath\'eodory formula for the symmetric polyconvex envelope]\label{cor:fspc}
Let $d\in \{2,3\}$. For any $f:\Scald\to \R$ bounded from below by a symmetric polyconvex function, it holds that
\begin{align*}
f^{\rm spc}(\eps) =\inf \Bigl\{\sum_{i=1}^{N} \lambda_i f(\eps_i):  \lambda_i\in [0, 1], \sum_{i=1}^{N} \lambda_i=1, \eps_i\in \Scald, \eps =\sum_{i=1}^{N}\lambda_i \eps_i,  M(\eps)\geq \sum_{i=1}^{N}\lambda_i M(\eps_i) \Bigr\}\end{align*}
for $\eps\in \Scald$
and $N\in \N$ with $N\geq \rho(d)+1$.
\end{corollary}

\begin{remark}\label{rem:123}
The previous corollary provides an explicit representation function in 
~Theorem~\ref{oldcharacterization}. Indeed, any symmetric polyconvex function $f:\Scald\to \R$ can be expressed as 
\begin{align*}
f(\eps)=g(\eps, M(\eps)) \quad \text{for $\eps\in \Scald$,}
\end{align*}
where $g:\Scald\times \Scalmd\to \R$ is given by $$g(\eps, \mu) =\inf \Bigl\{\sum_{i=1}^{N} \lambda_i f(\eps_i): \lambda_i\in [0,1],  \sum_{i=1}^{N} \lambda_i=1, \eps_i\in \Scald, \eps=\sum_{i=1}^{N} \lambda_i\eps_i, \mu\ge\sum_{i=1}^{N}\lambda_iM(\eps_i) \Bigr\}.$$
for $(\eps, \mu)\in \Scald\times \Scalmd$ and $N\in \N$ with $N\geq \rho(d)+1$. 
It is straightforward to verify that the function $g$ is convex 
and nonincreasing in the second variable.
\end{remark}

\section{Charath\'eodory formula for symmetric polyconvex hulls 
} \label{sec:4}

The next theorem is one
of the main results of this work. It provides a Carath\'eodory-type formula for the symmetric polyconvex hull of a compact set in $\Scald$ that involves only symmetric matrices, which is a natural analogue of \cite[Proposition 7.27]{Dac08} in the setting without symmetry. 
For any set $E\subset\Scald$, 
let us denote in the following
$$\Mcal(E):=\{(\eps,M(\eps)):\eps\in E\}\subset\Scald\times\Scalmd.$$
Moreover, $p_1:\Scald\times\Scalmd\to\Scald$ stands for the projection
onto the first component.

\begin{theorem}[Representation of symmetric polyconvex hulls]\label{carasympol3d}
Let $d\in \{2,3\}$ and $K\subset \Scald$ be compact.
Then, 
\begin{align}\label{eqhull}
K^{\rm spc}=p_1\left(\Mcal(\Scald) \cap \left[\Mcal(K)^{\rm co}+ \left(\{0\}\times\R_+^{m(d)\times m(d)}\right)\right]\right),
\end{align}
or equivalently,
\begin{align} \label{eqhull2}
K^{\rm spc} &=\Bigl\{\eps=\sum_{i=1}^{N}\lambda_i\eps_i\,:\,\eps_i\in K,\lambda_i\in[0,1],
\sum_{i=1}^{N}\lambda_i=1
\text{\ and\ } 
\ M(\eps)\ge \sum_{i=1}^{N}\lambda_i M(\eps_i)\Bigr\}
\end{align}
for any $N\in \N$ with $N\geq \rho(d)+1$.
\end{theorem}

\begin{proof} 
In the following, we write $\eps':=(\eps, M(\eps))$ and denote the right-hand sides in~\eqref{eqhull} and~\eqref{eqhull2} by $H_1$ and $H_2$, respectively.  \smallskip

\textit{Step~1: ``$H_1=H_2$''.} 
By the classical Carath\'eodory theorem, one has that $\eps\in \Scald$ is an element of $H_1$ if and only if there are $\eps_i\in K$ and $\lambda_i\in [0,1]$ for $i=1, \ldots, N$ with $N\geq \rho(d)+1$  and  $\alpha\in\R^{m(d)\times m(d)}_+$ such that  $\sum_{i=1}^{N}\lambda_i=1$ and 
$$(\eps, M(\eps)) = \Bigl(\sum_{i=1}^{N}\lambda_i\eps_i, \sum_{i=1}^{N}\lambda_i M(\eps_i)+\alpha\Bigr).$$
Since the matrix $\alpha$ being positive semidefinite is equivalent to $M( \eps)\geq \sum_{i=1}^{N}\lambda_i M(\eps_i)$, the claim   follows  immediately. \smallskip

\textit{Step~2: ``$H_2 \subset \Kspc$''.} 
This is a direct consequence of the  characterization of symmetric polyconvex functions in Theorem~\ref{theo:charfunctions23}.\smallskip

\textit{Step~3: ``$\Kspc \subset H_1$''.}   Arguing by contradiction, we take $\eps\in \Kspc\setminus H_1$. Our argument relies on a classical separation theorem for convex sets. Precisely,  we observe that  $$H_1':= \Mcal(K)^{\rm co}+ \bigl(\{0\}\times\R^{m(d)\times m(d)}_+\bigr)$$ is a closed convex set in $\Scald\times \Scalmd$, given that $K$, and therefore also $\Mcal(K)^{\rm co}$, is compact. Since $\eps'=(\eps,M(\eps))\notin H_1'$, there exists  $B:=(B_1,B_2)\in \Scald\times \Scalmd$ such that 
\begin{align}\label{sepcof}
B:(\eps'-\eta')<0 \qquad \text{for every $\eta'\in H_1'$,}
\end{align}
cf.~e.g.~\cite[Theorem~2.10]{Dac08}. 

A test of~\eqref{sepcof} with suitable matrices in $H_1'$ 
will allow us to deduce the desired contradiction. 
For any $\mu\in K$, any vector
$v\in\R^{m(d)}$ and any $t\in\R$, the element
$(\mu, M(\mu)+t^2v\otimes v)$ lies in $H_1'$, and consequently,
\begin{align}\label{sepcof2}
B_1:(\eps-\mu)+B_2:(M(\eps)- M(\mu)-t^2v\otimes v)<0 \quad \text{ for all $t\in\R$.}
\end{align}
If we divide this inequality by $t^2$ and let $t$ tend to infinity, it follows that $B_2:(v\otimes v)\ge0$. Considering that $v\in \R^{m(d)}$ was arbitrary, this implies 
\begin{align}\label{B2psd}
B_2\geq 0.
\end{align}
In the next step, we return to $\eqref{sepcof2}$ and set $v=0$, which gives
$B_1:(\eps-\mu)+B_2:(M(\eps)-M(\mu))<0,$
or equivalently,
\begin{align}\label{098}
-(B_1:\mu)-(B_2: M(\mu))<-(B_1:\eps)-(B_2: M(\eps))
\end{align}
for every $\mu\in K$. 

Let us now define an auxiliary function on $\Scald$ by
\begin{align*}
f(\mu):=-(B_1:\mu)-(B_2: M(\mu))\qquad \text{ for $\mu\in \Scald$. }
\end{align*} 
Since $f$ is the sum of an affine, hence symmetric polyaffine, function
and a quadratic form that is symmetric polyconvex due to the positive
semidefiniteness of $B_2$ by~\eqref{B2psd}, it follows
from~\cite[Proposition~4.5 and Corollary~5.9]{BKS19} that $f$ is
symmetric polyconvex.
With the use of $f$, the estimate~\eqref{098} can be rewritten  as
\begin{align*}
f(\mu)<f(\eps) \qquad \text{for all $\mu\in K$,}
\end{align*}
so that we conclude from the compactness of $K$ along with the continuity of $f$ that
\begin{align*}
\sup_{\mu\in K}f(\mu) = \max_{\mu\in K} f(\mu)<f(\eps).
\end{align*} 
This contradicts $\eps\in \Kspc$ and finishes the proof.
\end{proof}

We conclude from Theorem~\ref{carasympol3d} in combination with~Lemma~\ref{lem:id_cof2} that the symmetric polyconvex hull of a compact set can alternatively be expressed  in the following way.

\begin{corollary} \label{represympoldif} Let $d\in \{2,3\}$ and $K\subset \Scald$ be compact.  Then,
\begin{align}\label{formula_554}
K^{\rm spc}=\Bigl\{\eps=\sum_{i=1}^{N}\lambda_i\eps_i :\eps_i \in K, \lambda_i\in [0,1], \sum_{i=1}^{N}\lambda_i =1\ \text{and}\ \sum_{1 \leq i<j\leq N}\lambda_i\lambda_j M(\eps_i-\eps_j)\leq 0\Bigr\}
\end{align}
for any $N\in \N$ with $N\geq \rho(d)+1$.
\end{corollary}

Based on the previous result, we establish a characterization for symmetric polyconvex sets which involves only minors up to second order, even in the three-dimensional setting. The following is a direct consequence of~\eqref{eqhull2}. 

\begin{corollary}[Characterization of symmetric polyconvexity for compact sets]\label{cor:equivsympoly3d}
Let $d\in \{2,3\}$. A compact set $K\in \Scald$ is symmetric polyconvex if and only if
any matrices $\eps_i\in K$ and $\lambda_i\in[0,1]$ for $i=1,2,\dots, N$ with a natural number $N\geq \rho(d)+1$ such that 
\begin{align*}
\sum_{i=1}^{N}\lambda_i=1 \quad \text{and}\quad M\Bigl(\sum_{i=1}^{N}\lambda_i\eps_i\Bigr)\ge\sum_{i=1}^{N}\lambda_i M(\eps_i)
 \end{align*}
satisfy $\sum_{i=1}^{N}\lambda_i\eps_i\in K$. 
\end{corollary}

\section{Applications to multi-well sets and $T_3$-structures}\label{sec:5}

In this section, we apply the representation formula for symmetric polyconvex hulls from Theorem~\ref{carasympol3d} to several compact sets of linear strains. 
Our focus lies on sets appearing in two- and three-well problems, on sets with at most one compatible pair,
and on $T_3$-structures, which form a special class of three-well sets in three dimensions. In each case, the symmmetric polyconvex hull provides an outer bound on the symmetric quasiconvex hull. 
 Our arguments allow us to recover several known results with short proofs (Section~\ref{sec:application1}) and to obtain an explicit analytical bound in a situation where mostly implicit or numerical results are available in the literature (Section~\ref{sec:T3}). 

\subsection{Generalized convex hulls of sets with few compatible linear strains}\label{sec:application1}
 
Recalling from Section~\ref{sec:notation} the definitions of (rank-one) compatibility, it is immediate to see that two matrices $\eps,\mu\in \Scald$ are compatible if and only if
\[
M(\epsilon-\mu)\leq 0,
\]
and rank-one compatible if and only if $M(\epsilon-\mu)=0$, see e.g.~\cite{Bha03}. 
Note that in dimension $d=3$, the early papers \cite{Koh91,BFJK94} equivalently introduce (rank-one) compatibility in the following way: 
two matrices $\epsilon,\mu\in\Scalthree$ are compatible if either
$\rank(\epsilon-\mu)=1$, or if $\rank(\epsilon-\mu)=2$ and $\epsilon-\mu$ has two nonzero eigenvalues of opposite signs. Rank-one compatibility corresponds to the first case.

We start 
with the most basic nontrivial example, a two-well set, whose symmetric
quasiconvex hull is classical, see the introduction and \cite{Koh91, BFJK94, Bha03}. 
\begin{proposition}
\label{poly2matrices}
  Let $d \in \{2,3\}$ and $\eps, \mu \in \Scald$ with $\eps \neq \mu$, and set $K = \{\eps, \mu\}$.
Then these three statements are equivalent: 
\begin{enumerate}
\item[$(i)$] K is symmetric polyconvex; 
\item[$(ii)$] K is symmetric lamination convex;
\item[$(iii)$] $\eps$ and $\mu$ are incompatible. 
\end{enumerate}
\end{proposition}

\begin{proof}
The implications $(i)\Rightarrow(ii)\Rightarrow(iii)$ are trivial in both cases $d=2$ and $d=3$, so that it remains to prove  $(iii)\Rightarrow (i)$.

\color{black}
Let $\eps, \mu\in \Scald$ be incompatible, meaning $M(\eps-\mu)\nleq 0$, and suppose to the contrary that $K$ is not symmetric polyconvex. By  Corollary~\ref{cor:equivsympoly3d} there exists a $\lambda\in[0,1]$ such that  
\begin{center}
$M\left(\lambda \eps+(1-\lambda)\mu\right)\ge\lambda M(\eps)+(1-\lambda) M(\mu)$ \quad and \quad $\lambda \eps+(1-\lambda)\mu \notin K$.
\end{center}
Since $\eps$ and $\mu$ are elements of $K$, one has $\lambda\in (0,1)$. 
By~Lemma~\ref{lem:id_cof2}, we conclude that $\lambda(1-\lambda)M(\eps-\mu)\le 0$, which contradicts the incompatibility of $\eps$ and $\mu$.
\end{proof}

As an immediate consequence of Proposition~\ref{poly2matrices} and the well-known properties of symmetric lamination and the other generalized convex hulls (see also \eqref{inclusion_hulls}), the following holds for sets consisting of two linear strains. 

\begin{corollary}\label{cor:twowell_hulls}
Let $K=\{\eps,\mu\}\subset \Scald$ with $d\in \{2,3\}$. 
\begin{enumerate}
\item[$(i)$] If $M(\eps-\mu)\nleq0$, then $\Kspc=K^{\rm sqc}=K^{\rm src}=K^{\rm slc}=K$.
\item[$(ii)$] If $M(\eps-\mu)\leq 0$, then $K^{\rm slc}=K^{\rm src}=K^{\rm sqc}=K^{\rm spc}=K^{\rm co} = [\eps,\mu]$.
\end{enumerate}
\end{corollary}

In particular, part $(ii)$ of Corollary~\ref{cor:twowell_hulls} applies to matrices in $\Scaltwo$ with equal trace, which are well-known to be compatible.\smallskip

We now turn from two-well to three-well sets and compare our results on symmetric polyconvex hulls  
with those of~\cite{CaM22_CalcVar} in the $2$d setting.
In the case of one or two compatible but not rank-one compatible pairs, the outer bound on the symmetric quasiconvex hull obtained in \cite[Theorem~2]{CaM22_CalcVar} coincides with the symmetric polyconvex hull characterized in Theorem~\ref{carasympol3d}.

\begin{proposition}\label{prop:comparison}
Let $K=\{\xi_1,\xi_2,\xi_3\}$ be a set of matrices in $\Scaltwo$ such that the affine space spanned by $ K$ has co-dimension one and suppose that either 
\begin{align*}
\det(\xi_2-\xi_1)<0,\ \det(\xi_3-\xi_1)<0 \quad \text{and}\quad \det(\xi_2-\xi_3)>0
\end{align*}
or 
\begin{align*}
\det(\xi_2-\xi_1)>0,\ \det(\xi_3-\xi_1)>0 \quad \text{and}\quad \det(\xi_2-\xi_3)<0.
\end{align*}
Then, 
\begin{align}\label{boundcap1}
K^{\rm spc} = \{\xi \in K^{\rm co}\,: \,0 \le h(\xi-\xi_0)\}
\end{align}
where $\xi_0 \in K^{\rm co}$
is uniquely determined  by $\det (\xi_0-\xi_2)=\det(\xi_0-\xi_3)=0$ and 
\begin{align}\label{hboundcap}
h(\mu)= \left[\Lambda:(\mu-\xi_2+\xi_0)\right]\det(\xi_1-\xi_0)-[\Lambda:(\xi_1-\xi_2)] \det \mu
\end{align}
for $\mu\in \Scaltwo$ with 
\begin{align}\label{Lambda}
\Lambda=\frac{ (\xi_2 -\xi_1)[(\xi_3 -\xi_1):(\xi_3 -\xi_2)] +(\xi_3 -\xi_1)[(\xi_2-\xi_1):(\xi_2 -\xi_3)]}{\sqrt{| \xi_2-\xi_1|^2| \xi_3-\xi_1|^2- [(\xi_2-\xi_1):(\xi_3-\xi_1)]^2}}, 
\end{align}
cf.~\cite[Theorem~2]{CaM22_CalcVar}.
\end{proposition}

\begin{proof}
 Let us denote by $\widehat{K}$ the set  appearing on the right hand side of \eqref{boundcap1}.  
We need to prove that the two sets $K^{\rm spc}$ and $\widehat{K}$ coincide. We assume without loss of generality that $\xi_1=0$, which implies, in particular, that $\xi_2$ and $\xi_3$ are linearly independent. The desired statement will follow from the following three steps. \smallskip

\textit{Step~1: Determining $K^{\rm spc}$.} Our argument is based on the representation formula in Corollary~\ref{represympoldif}. 
Indeed, since for any $\lambda_1, \lambda_2, \lambda_3\in [0,1]$, 
\begin{align*}
 -\sum_{1\leq i<j\leq 3} \lambda_i\lambda_j M(\xi_i-\xi_j) = 
- \lambda_1\lambda_2\det \xi_2-\lambda_1\lambda_3\det \xi_3-\lambda_2\lambda_3\det(\xi_2-\xi_3),
\end{align*}
it follows that
\begin{align}\label{KspcCapella}
\begin{split}
K^{\rm spc} =
\left\{\xi=\sum_{i=1}^3 \lambda_i\xi_i: \lambda_i\in [0,1], \sum_{i=1}^3 \lambda_i=1, -\lambda_1\lambda_2\det \xi_2-\lambda_1\lambda_3\det \xi_3 - \lambda_2\lambda_3\det(\xi_2-\xi_3)\ge0\right\}. 
\end{split}
\end{align}
\color{black}
\medskip

\textit{Step~2: Rewriting $\widehat{K}$.}
 Since the denominator in the expression of $\Lambda$ is positive and $h$ is linear with respect to $\Lambda$, we will drop the denominator in the following without affecting the inequality in $\eqref{boundcap1}$. 
 Hence, recalling that $\xi_1=0$, 
 for the rest of the proof,
 we will consider instead of~\eqref{hboundcap} and~\eqref{Lambda} the simplified versions
 \begin{align*}
h(\mu)=[\Lambda:(\mu-\xi_2+\xi_0)]\det\xi_0+(\Lambda:\xi_2)\det \mu \qquad\text{for $\mu\in \Scaltwo$,}
\end{align*}
and
\begin{align*}
\Lambda=|\xi_2|^2\xi_3+|\xi_3|^2 \xi_2-(\xi_2:\xi_3) (\xi_2+\xi_3),
\end{align*}
noting in particular that
\begin{align}\label{Schwartz}
 \Lambda : \xi_2  = \Lambda: \xi_3 
	      	=|\xi_2|^2|\xi_3|^2-( \xi_2:\xi_3)^2 >0. 
\end{align}
For any $\xi \in K^{\rm co}$ given by the convex combination $$\xi=\sum_{i=1}^3\lambda_{i} \xi_i = \lambda_2\xi_2+\lambda_3\xi_3$$ with weights $\lambda_1, \lambda_2, \lambda_3\in [0,1]$ such that $\sum_{i=1}^3\lambda_i=1$, we then find in view of~\eqref{Schwartz} that
\begin{align}\label{hhh}
\begin{split}
h(\xi-\xi_0) &= [\Lambda:(\xi-\xi_2)]\det \xi_0 + (\Lambda: \xi_2) \det(\xi-\xi_0)  \\ &
=  (\Lambda :\xi_2)\left[(\lambda_2+\lambda_3-1)\det \xi_0+\det (\xi-\xi_0)\right]\\ &=  (\Lambda :\xi_2)\left[-\lambda_1 \det \xi_0+\det (\xi-\xi_0)\right]\\ & =   (\Lambda :\xi_2)[ \det \xi - \lambda_2 \det \xi_2-\lambda_3\det \xi_3].
\end{split}
\end{align}
Here, the last identity exploits \eqref{formula:minorsF+G} and~\eqref{formula:minorsF+GA2d} together with $\det(\xi_0-\xi_2)=\det(\xi_0-\xi_3)=0$, which yields
\begin{align*}
\det(\xi-\xi_0) &= \det \xi + \det \xi_0 -\cof \xi_0:\xi  \\ & = \det \xi +\det \xi_0 -   \lambda_2 (\cof \xi_0:\xi_2) - \lambda_3 (\cof \xi_0:\xi_3) \\& =\det \xi + \det \xi_0 -\lambda_2(\det \xi_0 + \det \xi_2 - \det(\xi_0-\xi_2)) - \lambda_3(\det \xi_0 + \det \xi_3 -\det(\xi_0-\xi_3) ) \\ 
&=\det\xi+\lambda_1\det\xi_0-\lambda_2\det\xi_2-\lambda_3\det\xi_3. 
\end{align*} 
Finally, in view of~\eqref{Schwartz}, we infer from~\eqref{hhh} that $\xi\in \widehat{K}$ if and only if 
\begin{align*}
 \det \xi \geq \lambda_2 \det \xi_2 + \lambda_3 \det \xi_3,
\end{align*}
or in other words,  
\begin{align}\label{boundcap}
\widehat{K} = \left\{\xi =\sum_{i=1}^3 \lambda_i \xi_i  : \lambda_i\in [0,1], \sum_{i=1}^3 \lambda_i =1,   \det \xi \geq \lambda_2 \det \xi_2 + \lambda_3 \det \xi_3\right\}. 
\end{align}
\color{black}
\smallskip

\textit{Step~3: Comparison.} 
Recalling that $\xi_1=0$ and by applying~\eqref{formula:minorsF+G} twice, one finds for any $\xi=\sum_{i=1}^3\lambda_{i} \xi_i$ with $\lambda_1, \lambda_2, \lambda_3\in [0,1]$ satisfying $\sum_{i=1}^3\lambda_i=1$  that
\begin{align*}
 \det\xi & =  \det(\lambda_2\xi_2+\lambda_3 \xi_3)=\lambda_2^2\det\xi_2  +\lambda_3^2\det\xi_3 -\lambda_2\lambda_3 A(\xi_2, -\xi_3) \\ &= 
\lambda_2^2\det\xi_2  +\lambda_3^2\det\xi_3 -\lambda_2\lambda_3 \bigl(\det (\xi_2-\xi_3) - \det \xi_2-\det \xi_3 \bigr) 
\\ &= \lambda_2(\lambda_2+\lambda_3) \det \xi_2 +\lambda_3(\lambda_2+\lambda_3) \det \xi_3 - \lambda_2\lambda_3 \det(\xi_2-\xi_3).
\end{align*}
Using $\lambda_2+\lambda_3 =1-\lambda_1$, we obtain
\begin{align*}
\det \xi -\lambda_2\det \xi_2 -\lambda_3 \det \xi_3  = -\lambda_1\lambda_2 \det \xi_2 -\lambda_1\lambda_3 \det \xi_3 -\lambda_2\lambda_3 \det(\xi_2-\xi_3).\end{align*} \color{black}
 In view of~\eqref{boundcap} and~\eqref{KspcCapella}, this allows us is to conclude that $\widehat{K} = K^{\rm spc}$,
as claimed.
\end{proof}

Moreover, we use our characterization of symmetric polyconvex hulls to confirm the statement of~\cite[Theorem~1]{CaM22_CalcVar} on the equality of all nonconvex hulls of  three-well sets with at least one rank-one compatible pair. 

\begin{proposition}\label{prop:rank-compatible}
 Let $K=\{\xi_1,\xi_2,\xi_3\}$ be a set of matrices in $\Scaltwo$ such that
 $\det(\xi_i-\xi_j)=0$ for some $i, j\in \{1,2,3\}$ with $i \neq j$. 
 Then,
 \begin{align*}
 K^{\rm slc}=K^{\rm src}=K^{\rm sqc}=K^{\rm spc}. 
 \end{align*}
\end{proposition}

 \begin{proof}
Without loss of generality, we assume that \( i=2 \) and \( j=3 \), i.e., 
\begin{align}\label{cond:detxi2xi3}
\det(\xi_2-\xi_3)=0.
\end{align}

Note first that if the affine space spanned by the matrices \( \xi_1, \xi_2 \) and $\xi_3$ has codimension \(2\), then there exist \( \xi_0, \eta \in \Scaltwo \) and $t_
i\in \R$ such that  
\[
\xi_i = \xi_0 + t_i \eta \quad \text{for $i=1,2,3$.}
\]
The condition \( \det(\xi_2-\xi_3)=0 \) forces \( \eta \) to be singular, that is, \( \det \eta = 0 \); hence
$\det(\xi_i-\xi_j)=0$ for any $i,j\in \{1,2,3\}$, 
meaning that the matrices \( \xi_i \) are pairwise compatible. Hence, all the hulls coincide.

Assume now that the affine space spanned by the three matrices has codimension \(1\).  
 It suffices to show that $K^{\rm spc}\subset K^{\rm slc}.$ 
Let $\xi\in K^{\rm spc},$ then by Corollary~\ref{represympoldif}  there exist $\lambda_i\in [0,1]$ with $i=1,2,3$ such that $\sum_{i=1}^3\lambda_i=1, \xi=\sum_{i=1}^3\lambda_i\xi_i$ and 
\begin{align}\label{eq54}
\lambda_1\lambda_2\det(\xi_1-\xi_2)+\lambda_1\lambda_3\det(\xi_1-\xi_3)\le0, 
\end{align}
cf.~\eqref{cond:detxi2xi3}.
If $\lambda_1=1$, then $\xi=\xi_1$, and if $\lambda_1=0,$ then $\xi=\lambda_2\xi_2+(1-\lambda_2)\xi_3$; in  both cases one finds that $\xi\in K^{\rm slc}.$ 

So, suppose from now on that $\lambda_1\in (0,1)$. Dividing~\eqref{eq54} by $\lambda_1(\lambda_2+\lambda_3)$ we obtain
\begin{align*}
\frac{\lambda_2}{\lambda_2+\lambda_3}\det(\xi_1-\xi_2)+\frac{\lambda_3}{\lambda_2+\lambda_3}\det(\xi_1-\xi_3)\le 0.
\end{align*}
We next exploit the rank-one affinity of the determinant  (see e.g.~\cite[Lemma~5.5]{Dac08}) along with the notation $\lambda:=\frac{\lambda_2}{\lambda_2+\lambda_3}$ to find
 \begin{align*}
\det(\xi_1-(\lambda \xi_2+(1-\lambda)\xi_3))
\le0,
\end{align*}
which means that $\xi_1$ and $\lambda \xi_2+(1-\lambda)\xi_3$ are compatible. Consequently,  $$\xi=\sum_{i=1}^3 \lambda_i\xi_i=\lambda_1 \xi_1+(\lambda_2+\lambda_3)(\lambda \xi_2+(1-\lambda)\xi_3)$$ lies in $K^{\rm slc}.$
\end{proof}

The remainder of this section deals with compact sets in $\Scaltwo$ containing at most one pair of compatible linear strains. 
As our next result shows, incompatible sets are symmetric polyconvex. 
This implies in particular that
all symmetric generalized convex hulls coincide and are trivial in the incompatible case, which was established first for symmetric lamination and symmetric quasiconvexity in~\cite[Theorem~2.3]{BFJK94}. Note that this contrasts with the classical non-symmetric setting, where pairwise rank-one incompatible sets such as the Tartar square~\cite{Tartar1993} can have nontrivial rank-one convex hulls. 
Moreover, in the presence of one rank-one compatible pair, 
the equality of all the symmetric hulls (though nontrivial) still holds. This was shown in \cite[Theorem~1]{CaM22_CalcVar} for three matrices; we extend it to sets $K \cup \{\eps, \mu\}$, where $K$ is any compact set of pairwise incompatible matrices and $\eps, \mu$ are rank-one connected. 
If a set contains one compatibility that is not of rank-one, however, we show that the symmetric polyconvex hull generally differs from the symmetric lamination convex one. 

\begin{proposition}\label{KAB2}
Let $K$ be a compact set in $\Scaltwo$ such that all elements of $K$ are pairwise incompatible and suppose that $\eps, \mu\in \Scaltwo\setminus K$ are not compatible with any element of $K$. Then, the following holds: 
\begin{itemize}
\item[$(i)$] If $\det(\eps-\mu)>0$, then $K\cup\{\eps,\mu\}$ is symmetric polyconvex.
\item[$(ii)$] If $\det(\eps-\mu)=0$, then 
\begin{align*}
\bigl(K\cup\{\eps,\mu\}\bigr)^{{\rm spc}} = 
\bigl(K\cup\{\eps,\mu\}\bigr)^{{\rm slc}} =K\cup[\eps,\mu].
\end{align*}
\item[$(iii)$]  There exist $K$ and $\eps, \mu$ as above with $\det(\eps-\mu)<0$ such that
\begin{align*}
\bigl(K\cup\{\eps,\mu\}\bigr)^{\rm spc} \supsetneq \bigl(K\cup\{\eps,\mu\}\bigr)^{\rm slc} = K\cup [\eps, \mu].
\end{align*}
\end{itemize}
\end{proposition}

\begin{proof}
In view of the representation of $\Kspc$ in~Corollary~\ref{represympoldif}, $(i)$ is simply due to the fact that all elements of $K\cup\{\eps,\mu\}$ are pairwise incompatible; indeed, the determinant of the difference of any two distinct elements is positive, so that~\eqref{formula_554} admits no nontrivial convex combinations.

 Regarding $(ii)$, we observe that $K\cup[\eps,\mu]\subset (K\cup \{\eps,\mu\})^{{\rm slc}}$ since $\eps$ and $\mu$ are rank-one compatible. The converse
follows by \eqref{formula_554} once we verify that 
 no element of $K $ is compatible with an element of the segment $[\eps,\mu]$. 
 Arguing via contradiction, we assume there exists $\gamma \in K$ and $\lambda\in(0,1)$ such that $\det(\gamma-\lambda \eps-(1-\lambda)\mu)\le0$. By the rank-one affinity of the determinant, we then obtain
\begin{align*}
\lambda \det (\gamma-\eps)+(1-\lambda)\det (\gamma-\mu)\le 0,
\end{align*}
in contradiction to the incompatibility of $\gamma$ with $\eps$ and $\mu$. 

To show $(iii)$, take the compatible, but not rank-one compatible, matrices
\begin{center}
$\eps=\begin{pmatrix}1&0\\0&2
\end{pmatrix}$ \quad and \quad $\mu=\begin{pmatrix}2&0\\0&1
\end{pmatrix}$, 
\end{center}
as well as $K=\{0\}$.
Then, $\det(\lambda \eps+(1-\lambda)\mu) = (\lambda+1)(2-\lambda)>0$ for every $\lambda\in (0,1)$, which means that there is no compatibility between $0$ and the segment $[\eps,\mu]$, and consequently,  $\{0,\eps,\mu\}^{\rm slc}=[\eps,\mu]\cup\{0\}.$ 
On the other hand, we find by Corollary~\ref{represympoldif} that 
\begin{align*} 
\{0,\eps,\mu\}^{\rm spc} & 
			=\left\{\lambda \eps+\tau\mu :\lambda,\tau \in[0,1],\ \lambda+\tau\leq 1,\  2(1-\lambda-\tau)(\lambda+\tau)-\lambda \tau \le0\right\}\\ \color{black}
			&=\left\{0,\eps,\mu\right\}^{\rm slc}\cup\left\{\lambda \eps+\tau \mu:  \lambda\in (0,1), \ \tfrac{1}{4} (2 - 5 \lambda)+\tfrac{1}{4} \sqrt{4 - 4 \lambda + 9 \lambda^2} \le \tau  < 1 - \lambda\right\}.
\end{align*}
Since the second set in the union above is nonempty, as one can see by taking e.g.~$\lambda=\tfrac{1}{2}$ and $\tau=\tfrac18 (\sqrt{17}-1 )$, this finishes the proof.
\end{proof}

 As we demonstrate next, the analogous statements of Proposition~\ref{KAB2}\,$(i)$ and $(ii)$
 in fact fail in 3d.

\begin{remark} \label{rem:example3d}
a) In three dimensions, symmetric polyconvexity does not hold in general for sets without compatible pairs, as the following simple example shows: Consider the set
\begin{align*}
K=\{\xi_1, \xi_2, \xi_3, \xi_4\}=\bigl\{0, \Ibb_3, {\rm diag}(1, -1, -1), \tfrac{1}{3}{\rm diag}(2, 6, -4)\bigr\} \subset \Scalthree.
\end{align*}
It is not difficult to check that the matrices $\xi_i$ for $i=1,2,3,4$ are pairwise incompatible, since $\cof (\xi_i-\xi_j)$ is not negative semidefinite for $i\neq j$.
Further, one computes that $\overline{\xi}:=\sum_{i=1}^4\frac{1}{4}\xi_i =\text{\rm diag\,}(\tfrac{2}{3}, \tfrac{1}{2}, -\tfrac{1}{3})$ satisfies
\begin{align*}
\cof \overline{\xi}-\sum_{i=1}^4\frac{1}{4}\cof \xi_i=0,
\end{align*}
which, by Corollary~\ref{represympoldif}, implies that $\overline{\xi}\in K^{\rm spc}$. Since $\overline{\xi}\notin K$, this shows that $K$ is not symmetric polyconvex. We remark that the $T_3$-structures discussed in Section~\ref{sec:T3} provide a further counterexample.
\smallskip

b)  Regarding $(ii)$, we consider the following counterexample:
Let $\eps, \mu\in\Scalthree$ and  $K=\{ \xi_1, \xi_2\}$ be given by
\begin{align*}
\eps=0, \quad \mu=\text{\rm diag\,}(0,0,2), \quad 
\xi_1=\text{\rm diag\,}( 1,3,-1), \quad \xi_2= \text{\rm diag\,}( 3,1,-2).
\end{align*}
The matrices $\eps$ and $\mu$ are rank-one compatible, while $\xi_1$ and $\xi_2$ are incompatible. Since the first two diagonal entries of $\xi_1-\gamma$ and $\xi_2-\gamma$ are positive for every $\gamma\in [\eps, \mu]$, $\xi_1$ and $\xi_2$ are both incompatible with the elements of $[\eps, \mu]$, and consequently, $(K \cup\{\eps,\mu\})^{\rm slc}=K\cup[\eps,\mu]$. 

For the convex combination
\begin{align*} 
\overline{\xi}:= \tfrac18 (\eps+\mu+3\xi_1+3\xi_2)
=\text{\rm diag\,} 
(\tfrac{3}{2},
\tfrac{3}{2},
-\tfrac{7}{8}),
\end{align*}
 we obtain that
\begin{align*}
\cof \overline{\xi} - (\tfrac18 \cof \eps + \tfrac18 \cof\mu + \tfrac38 \cof \xi_1 +\tfrac38 \cof \xi_2) & = \text{\rm diag\,}(-\tfrac{21}{16}, -\tfrac{21}{16}, \tfrac{9}{4}) + \text{\rm diag\,}(-\tfrac{15}{8}, - \tfrac{21}{8}, \tfrac{9}{4}) \\ & =  \text{\rm diag\,}(\tfrac{9}{16}, \tfrac{21}{16}, 0)\geq 0.
\end{align*}
Hence, the cofactor relation in~\eqref{eqhull2} of Theorem~\ref{carasympol3d} is satisfied, showing that $\overline{\xi}\in (K\cup\{\eps, \mu\})^{\rm spc}$. Since $\overline{\xi}\notin K\cup [\eps, \mu]$, we conclude that $(K\cup\{\eps, \mu\})^{\rm spc}\supsetneq (K \cup\{\eps,\mu\})^{\rm slc}$.
\end{remark}

\subsection{Symmetric polyconvex hulls of~\boldmath{$T_3$}-structures}\label{sec:T3}
\begin{figure}[h]
    \centering
\begin{tikzpicture}[>=Stealth, line cap=round, line join=round, scale=1.0]

\coordinate (xi1) at (0, 3.5);
\coordinate (xi2) at (3.5,-2);
\coordinate (xi3) at (-5.5,-2);

\coordinate (J1)  at (0.5,1.25);   
\coordinate (J2)  at (1,-1);   
\coordinate (J3)  at (-1.67, 0.07);   

\fill[blue!20, thick] (xi1)--(J2)--(xi2)--cycle;

\draw[black!40, thick] (xi1)--(xi2)--(xi3)--cycle;

\fill[orange!40] (J1)--(J2)--(J3)--cycle;


\draw[orange!80!black, very thick] (xi3) -- (J1);

\draw[orange!80!black, very thick] (xi1) -- (J2);

\draw[orange!80!black, very thick] (xi2)-- (J3);

\fill (xi1) circle (2pt);
\fill (xi2) circle (2pt);
\fill (xi3) circle (2pt);


\fill[orange!80!black] (J1) circle (2pt);
\fill[orange!80!black] (J2) circle (2pt);
\fill[orange!80!black] (J3) circle (2pt);

\node[black, right]      at ($(xi1)+(0.15,0.05)$) {$\xi_1$};
\node[black, above right]      at ($(xi2)+(0.05, 0.15)$) {$\xi_2$};
\node[black, above left] at ($(xi3)+(-0.05,0.15)$) {$\xi_3$};

\coordinate (xi) at (1.7, -0.3);
\fill (xi) circle (2pt);
\node[black, right]      at ($(xi)+(0.1,0.0)$) {$\eps$};
\coordinate (x) at (2, -1.4);
\fill (x) circle (1pt);
\coordinate (y) at (0.76, 0.08);
\fill (y) circle (1pt);

\draw[dashed]  (x)--(xi);
\draw[dashed] (y)--(xi);

\node[green!80!black, right]      at ($(x)+(-0.8,0.00)$) {$y$};
\node[blue!80!black, right]      at ($(y)+(-0.3, -0.5)$) {$x$};

\draw[very thick, green!80!black] (x)--(J2);
\draw[very thick, blue!80!black] (y)--(J2);

\fill (x) circle (1pt);
\fill (y) circle (1pt);

\fill[orange!80!black] (J2) circle (2pt);

\node[orange!80!black, right]      at ($(J1)+(0.05,0.05)$) {$J_1$};
\node[orange!80!black, below]      at ($(J2)+(-0.2,-0.0)$) {$J_2$};
\node[orange!80!black, above left] at ($(J3)+(-0.05,0.05)$) {$J_3$};

\node[orange!80!black, right] at (-1.1, 1.6) {$K^{\rm rsc}$};
\node[blue!40, right]          at (2.6,0.5) {$[\,\xi_1,J_2,\xi_2\,]$};

\end{tikzpicture}
     \caption{Illustration of a $T_3$-structure $K_3=\{\xi_1, \xi_2, \xi_3\}$ along with its compatible lines. The union of the inner triangle and the three arms connecting it to $\xi_1,\xi_2,\xi_3$ is highlighted in orange. The point $\eps$ can be expressed in the coordinates $x$ and $y$ as $\eps -J_2= x (\xi_1-J_2)+ y(\xi_2-J_2)$ with $x, y\in [0,1]$ such that $x+y\leq 1$. } \label{fig:T3}
\end{figure}
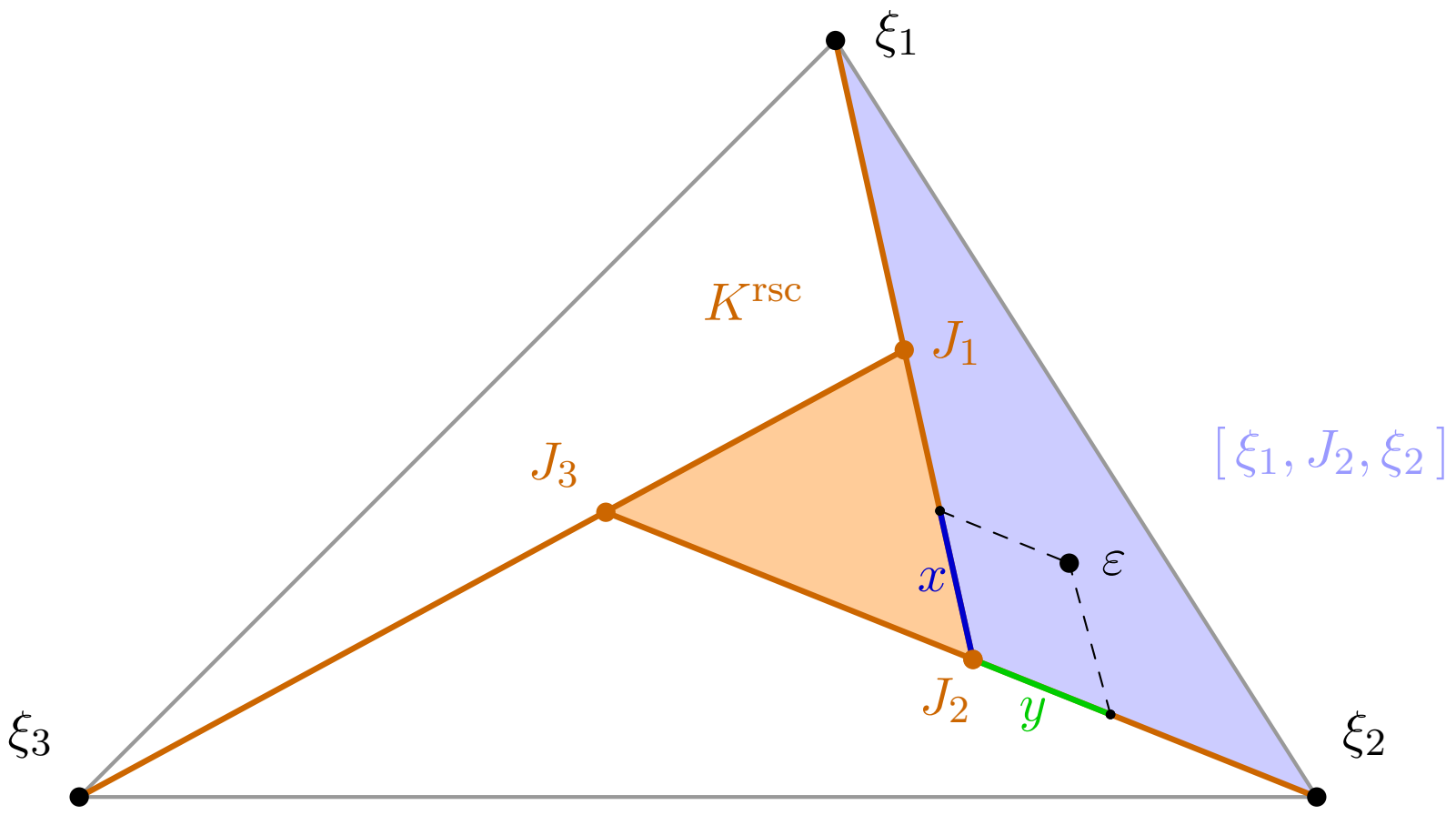

 This section focuses on sets of three symmetric $(3\times 3)$-matrices forming a $T_3$-structure as 
 in~\cite[Lemma~3.3]{BFJK94}; precisely, let $K_3$ be a set of three diagonal matrices, $K_3=\{\xi_{1},\xi_{2},\xi_{3}\}$, where
\begin{align}\label{xiT3}
\xi_{1}=\text{diag}(\eta_1, \eta_2,\eta_3),\ \ \xi_{2}=\text{diag}(\eta_2, \eta_3,\eta_1),\ \ \xi_{3}=\text{diag}(\eta_3, \eta_1,\eta_2)
\end{align}
with $\eta_1, \eta_2,\eta_3\in \R$ such that 
\begin{align}\label{assumptions eta}
\text{$\eta_2<\eta_1<\eta_3$ and $\eta_2+\eta_3>2\eta_1$; }
\end{align}
further, the matrices $J_1,J_2,$ and $J_3$ are given by
$$
J_1=\text{diag}(\eta_1, \eta_1,\eta_2+\eta_3-\eta_1),\ \ J_2=\text{diag}(\eta_1, \eta_2+\eta_3-\eta_1,\eta_1),\ \ J_3=\text{diag}(\eta_2+\eta_3-\eta_1, \eta_1,\eta_1).
$$
By construction, the diagonal matrices $\xi_1, \xi_2, \xi_3$ are pairwise incompatible. For $i=1,2,3$, the matrices $\xi_i$ and $J_{i+1}$ are compatible and $J_i\in [\xi_{i},J_{i+1}]$ with $\xi_4:=\xi_1$ and $J_4:=J_1$, see Figure~\ref{fig:T3} for an illustration. 

 The theory developed so far allows us to contribute  a new outer bound  regarding the outstanding problem of characterizing the symmetric quasiconvex hulls of $T_3$-structures of the form $K_3$.
In the following, we will assume without loss of generality that $\eta_1=0$, otherwise we subtract $\text{diag}(\eta_1, \eta_1, \eta_1)$ from all the involved matrices. 
Hence,~\eqref{assumptions eta} becomes
\begin{align}\label{assumption_eta0}
    \eta_2<0<\eta_3 \quad \text{and} \quad \eta_3>-\eta_2.
\end{align}

\begin{figure}[h]
     \centering
  \includegraphics[width=0.6\linewidth]{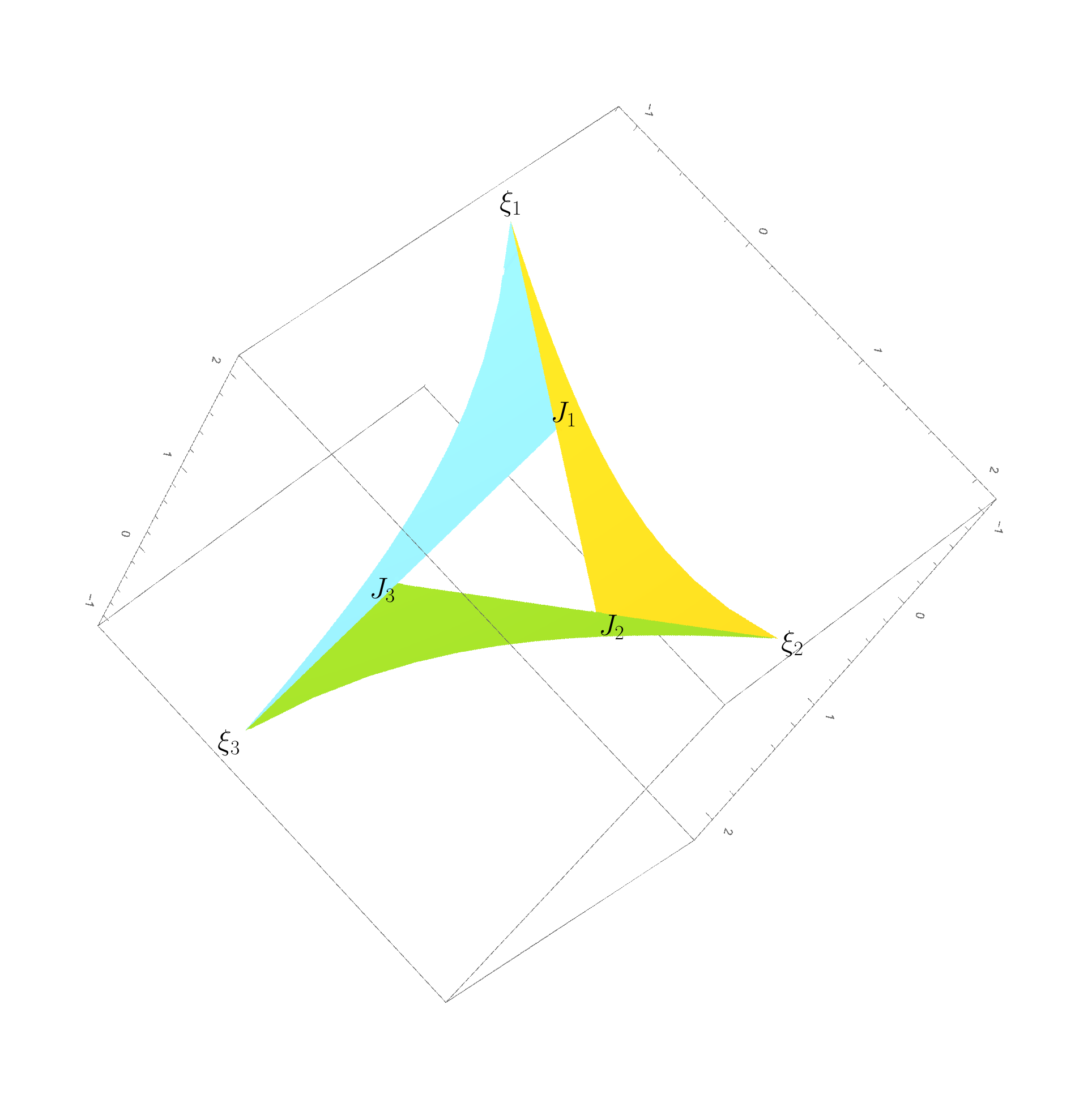}
     \caption{Illustration of the symmetric polyconvex hull of the $T_3$-structure $K_3=\{\xi_1, \xi_2, \xi_3\}$; the three colors indicate the intersection with the three triangles $[\xi_1, J_2, \xi_2]$, $[\xi_2, J_3, \xi_3]$, and $[\xi_3, J_1, \xi_1]$.  Here, $\eta_1=0$, $\eta_2=-1$, $\eta_3=2$. } \label{fig:T3spc}
\end{figure}

As for inner bounds on $K_3^{\rm sqc}$, it follows from the construction in~\cite[Section~3]{BFJK94} (see also~\cite[Proposition~4.9]{ChS13}) that the symmetric rank-one convex hull of the $T_3$-structure contains
 the union of the triangle $\{J_1, J_2, J_3\}^{\rm co}$, for which we also write $[J_1, J_2, J_3]$, with the three line segments connecting $\xi_i$ with $J_i$ for $i=1,2,3$,
that is, 
\begin{align}\label{rankonehull_T3}
    K_3^{\rm src} \supset [J_1, J_2, J_3]\cup [\xi_1, J_1]\cup [\xi_2, J_2]\cup [\xi_3, J_3]=: \widehat{K}.
\end{align}
While the convex hull $K_3^{\mathrm{co}}= [\xi_1, \xi_2, \xi_3]$ provides an immediate outer bound on  $K_3^{\rm sqc}$, the following proposition yields a sharper outer bound by explicitly charaterizing the symmetric polyconvex hull $K_3^{\rm spc}$ via Theorem~\ref{carasympol3d}, cf.~Figure~\ref{fig:T3spc}.

Since $K_3^{\rm spc}  \subset K_3^{\mathrm{co}}$ and the inner triangle is already contained in $K_3^{\mathrm{src}} \subset K_3^{\rm spc}$ by \eqref{rankonehull_T3}, it remains to charaterize $K_3^{\rm spc}$ in the outer triangles. As the arguments for treating the three outer triangles are analogous, it suffices to consider $[\xi_1,J_2,\xi_2]$, cf.~Figure~\ref{fig:T3}.

  \begin{proposition}[Symmetric polyconvex hulls of \boldmath{$T_3$}-structures]\label{lem:T3spc} Let $K_3=\{\xi_1, \xi_2, \xi_3\}$ be as in~\eqref{xiT3}, with $\eta_1=0$, satisfying~\eqref{assumption_eta0}. For $\eps \in [\xi_1, J_2, \xi_2]$, write 
 $$\eps -J_2 = x(\xi_1-J_2) + y(\xi_2-J_2), $$
 where $x, y\in [0,1]$ with $x+y\leq 1$. 
 Then $\eps \in K_3^{\rm spc}$ if and only if 
 \begin{align*}
 y \leq  \frac{-\eta_2\eta_3 (1-x)}{(\eta_2^2+\eta_3^2)x-\eta_2\eta_3 (1+x)}.
 \end{align*}
  Analogous representations hold for the intersections of $K_3^{\rm spc}$ with the triangles $[\xi_2, J_3, \xi_3]$ and $[\xi_3, J_1, \xi_1]$. \ase
 \end{proposition}

 \begin{proof}
 Let $\eps \in [\xi_1, J_2, \xi_2]$. Then  $\eps$ is in the positive quadrant of the two-dimensional space spanned by 
\begin{align*}
  \xi_{1}-J_2 = \text{diag}(0,-\eta_3,{\eta_3})  \quad \mbox{ and }\quad \xi_{2}-J_2 = \text{diag}(\eta_2,-\eta_2,0),  
\end{align*}
 i.e., that there exist  $x,y\in[0,1]$ with $x+y\le1$ such that 
\begin{align}\label{ximinusJ2_spc}
    \eps-J_2 &=x(\xi_{1}-J_2)+y(\xi_{2}-J_2)
=\text{diag}(\eta_2y,-\eta_3x-\eta_2y,\eta_3x).
\end{align}
The goal for the remainder of the proof is to determine the coordinates $x$ and $y$ of the point $\eps-J_2$  such that $\eps \in K_3^{\rm spc}$. 

From the representation formula of $K_3^{\rm spc}$ in~\eqref{eqhull2} of Theorem~\ref{carasympol3d}, we conclude that there are $\lambda_i\in [0,1]$ for $i=1,2,3$ with $\sum_{i=1}^3 \lambda_i=1$ such that 
$\eps=\sum_{i=1}^3 \lambda_i\xi_i$ and 
\begin{align}\label{C}
C:=\cof \eps- \sum_{i=1}^3 \lambda_i \cof\xi_i\geq 0.
\end{align}
In view of~\eqref{ximinusJ2_spc} and  $J_2=\text{diag}(0, \eta_2+\eta_3,0)$ due to the assumption $\eta_1=0$, one has that 
\begin{align}\label{xiStep3}
    \eps= \text{diag}\bigl(\eta_2y, -\eta_3x-\eta_2y +\eta_2+\eta_3, \eta_3x\bigr). 
\end{align}
 We therefore conclude together with the definitions of the matrices $\xi_1, \xi_2, \xi_3$ in~\eqref{xiT3} (again with $\eta_1=0$) that the weights $\lambda_1,\lambda_2 $ and $\lambda_3$ need to solve the linear system 
  \begin{align}\label{linear system}
  \begin{split}
  \eta_2\lambda_2 + \eta_3\lambda_3 & = \eta_2 y,\\ 
  \eta_2\lambda_1 + \eta_3\lambda_2 & = -\eta_3x-\eta_2y +\eta_2+\eta_3,\\
  \eta_3\lambda_1 + \eta_2\lambda_3&  = \eta_3x.
  \end{split}
  \end{align}
  With $r(\eta):= \eta_2^2-\eta_2\eta_3+\eta_3^2 \geq -\eta_2\eta_3>0$,
  the unique solution to~\eqref{linear system} is given by 
  \begin{align*}
  \lambda_1 &=r(\eta)^{-1}\bigl(\eta_2^2- \eta_2^2y-\eta_2\eta_3 x+ \eta_3^2x\bigr),\\[0.2cm]
  \lambda_2 &=r(\eta)^{-1} \bigl(\eta_3^2 -\eta_3^2x-\eta_2\eta_3y+\eta_2^2y\bigr),\\[0.2cm]
  \lambda_3 &=r(\eta)^{-1}\eta_2\eta_3(x+y-1).
  \end{align*}
 Since $x,y\in [0,1]$ with $x+y\leq 1$ and $\eta_2 < 0 < \eta_3$, the weights $\lambda_1, \lambda_2, \lambda_3$ are nonnegative and their sum equals one. By the uniqueness of the weights and Theorem~\ref{carasympol3d}, we conclude that $\eps\in K_3^{\rm spc}$ if and only if $C\geq 0$. Since $C$ is diagonal, this is equivalent to the nonnegativity of the diagonal entries, and algebraic calculations yield
\begin{align} \begin{split}\label{system_inequalities}
 r(\eta)\bigl(\eta_3^2x(1-x)- \eta_2 \eta_3 xy \bigl)-\eta_2^3\eta_3(1-x-y)\ge0,\\
 r(\eta)\eta_2\eta_3xy+ \eta_2^2\eta_3^2(1-x-y) \ge0,\\
 r(\eta)\bigl(
\eta_2^2y(1-y) -\eta_2\eta_3xy \bigr) - \eta_2\eta_3^3(1-x-y)\ge0,\color{black}
 \end{split}
\end{align}
Since all terms in the first and third inequalities of~\eqref{system_inequalities} are nonnegative (recall~\eqref{assumption_eta0} and $x, y\geq 0$ with $x+y\leq 1$), these two inequalities are automatically satisfied.  Thus $C\geq 0$ 
is equivalent to 
\begin{align*}
    r(\eta) xy\leq -\eta_2\eta_3 (1-x-y).
\end{align*}
Since $r(\eta) x - \eta_2\eta_3 > 0$, this in turn is equivalent to 
\begin{align*}
y \leq \frac{-\eta_2\eta_3 (1-x)}{r(\eta)x-\eta_2\eta_3} = \frac{-\eta_2\eta_3 (1-x)}{(\eta_2^2+\eta_3^2)x-\eta_2\eta_3 (1+x)},
\end{align*}
which proves the claim. 
\end{proof}

 \section*{Acknowledgements}
 CK thanks Florian Gammer for interesting discussions on the topic of this paper.
The authors  gratefully acknowledge the support of the National Higher School of Mathematics (NHSM), Algiers, for several research stays of OB at the University of W{\"u}rzburg and at the Catholic University of Eichst{\"a}tt-Ingolstadt. CK and AS  would like to thank the Mathematisches Forschungsinstitut Oberwolfach (MFO) for its hospitality and support during Workshop 2410 ``Mechanics of Materials: Multiscale Design of Advanced Materials and Structures'', where part of this work was carried out.

\section*{Statement on the use of artificial intelligence and Mathematica}

During the preparation of this manuscript, the authors used Claude Opus 5.5 (Anthropic) and Copilot (Microsoft) as a writing assistant, including support with the literature context and the creation of  the illustrative   Figure~\ref{fig:T3}. The tool was also used for proofreading, which led to a few minor corrections, a new version of the counterexample of Remark~\ref{rem:example3d} b), as well as to further improvements in the presentation. 
 No generative AI tools were used to develop the mathematical ideas or the main results. Some symbolic computations in the proof of Proposition~\ref{lem:T3spc} were carried out with Mathematica (Wolfram Research), which was also used to create the illustrative  Figure~\ref{fig:T3spc}.
 The authors reviewed and edited all content and take full responsibility for the paper.


\bibliography{SymmetricPolyconvexity}{}
\bibliographystyle{abbrv}
\end{document}